\documentclass[11pt, reqno]{amsart}
\usepackage{amssymb}
\usepackage{amsbsy}
\usepackage[colorlinks,linkcolor=blue,citecolor=blue,pagebackref,bookmarksnumbered=true]{hyperref}
\hypersetup{pdftitle={The Christoffel\textendash{}Minkowski problem},
  pdfauthor={Jiaqi Hu and Ge Xiong},
  pdfsubject={Existence and uniqueness for area measures of convex bodies},
  pdfkeywords={Convex body, area measure, Christoffel\textendash{}Minkowski problem, simple polytope}}
\renewcommand{\baselinestretch}{1.2}
\makeatletter
\renewcommand{\section}{\@startsection{section}{1}%
  \z@{.7\linespacing\@plus\linespacing}{.5\linespacing}%
  {\normalfont\bfseries\centering\let\@secnumfont\bfseries}}
\makeatother

\newtheorem{theorem}{Theorem}[section]
\newtheorem*{mainrestatement}{Theorem}
\newtheorem{lemma}[theorem]{Lemma}
\newtheorem{corollary}[theorem]{Corollary}

\newtheorem*{cmproblem}{Christoffel--Minkowski problem}
\theoremstyle{definition}
\newtheorem*{extremumproblem}{Extremum problem}

\newtheorem{example}[theorem]{Example}

\theoremstyle{remark}
\newtheorem{remark}[theorem]{Remark}
\numberwithin{equation}{section}

\makeatletter
\newenvironment{lemmaparts}[1][ii]{%
  \renewcommand{\theenumi}{\roman{enumi}}%
  \begin{list}{\textup{(\theenumi)}}{%
    \usecounter{enumi}%
    \settowidth{\labelwidth}{\textup{(#1)}}%
    \setlength{\leftmargin}{\dimexpr\labelwidth+\labelsep\relax}%
  }%
}{\end{list}}

\newenvironment{cmconditions}{%
  \begin{list}{}{%
    \settowidth{\labelwidth}{\condl{3}}%
    \setlength{\leftmargin}{\dimexpr\labelwidth+\labelsep\relax}%
    \setlength{\itemsep}{.4em}%
  }%
}{\end{list}}
\makeatother

\newcommand{\R}{\mathbb R}
\newcommand{\Sph}{\mathbb S^{n-1}}
\newcommand{\Kc}{\mathcal K^n}
\newcommand{\Cc}{\mathcal C^n}
\newcommand{\Mcal}{\mathcal M}
\newcommand{\ip}[2]{\langle #1,#2\rangle}
\newcommand{\dd}{\,\mathrm d}
\newcommand{\vol}{\operatorname{vol}}
\newcommand{\supp}{\operatorname{supp}}
\newcommand{\Span}{\operatorname{span}}
\newcommand{\cond}[1]{\ensuremath{(\mathrm{C}_{#1})}}
\newcommand{\condl}[1]{\ensuremath{(\mathrm{C}^{\prime}_{#1})}}
\newcommand{\Area}[1]{A_{#1}}
\newcommand{\Radius}[1]{R_{#1}}
\newcommand{\Mean}[1]{\Phi_{#1}}
\newcommand{\FacetMean}[1]{\widehat{\Phi}_{#1}}
\newcommand{\probS}[1]{\bar S_{#1}}
\newcommand{\facetS}[1]{\widehat S_{#1}}
\newcommand{\weight}{\beta}
\newcommand{\capmean}{\mathcal A}

\begin{document}
%title
\begin{center}
{\Large\bfseries The Christoffel--Minkowski problem}\\[15pt]
{\large\bfseries Jiaqi~~~Hu$^1$\hspace{3em}Ge~~~Xiong$^2$}\\[10pt]
{\small
1. School of Mathematics, Hangzhou Normal University, Hangzhou, 311121, P. R. China\\[2pt]
2. School of Mathematical Sciences, Key Laboratory of Intelligent Computing and Applications\\
(Ministry of Education), Tongji University, Shanghai, 200092, P. R. China\par}
\end{center}

\begin{NoHyper}
\footnotetext{\scriptsize E-mail addresses: 1. hujiaqi@hznu.edu.cn; \ \ 2. xiongge@tongji.edu.cn\par
Research of the authors was supported by NSFC No.~12301073 and NSFC No.~12626204.}
\end{NoHyper}

\begin{center}
\vspace{9pt}
\begin{minipage}{14.2cm}
{\bf Abstract.} For each $1\le i\le n-1$, we give necessary and sufficient
conditions for a finite nonnegative Borel measure on $\Sph$ to be the
$i$th area measure of a convex body in $\R^n$. Such a body is unique up
to translation. The main condition is a crucial geometric inequality
relating the prescribed measure to the facet weights of an arbitrary simple
polytope. For $i=1$ and $i=n-1$, the solutions to the classical
Christoffel and Minkowski problems are recovered,~respectively.



\end{minipage}\par
\vspace{9pt}
\end{center}

\section{Introduction}\label{sec:intro}

A convex body in Euclidean $n$-space $\R^n$, $n\ge2$, is a compact convex
set with nonempty interior. Denote by $\Kc$ and $\Cc$ the classes of
convex bodies and nonempty compact convex sets in $\R^n$, respectively.
Let $B$ be the closed unit ball centered at the origin $o$ and write
$\Sph=\partial B$.
For $K\in\Cc$, the support function $h_K\colon\R^n\to\R$ is defined by
$h_K(u)=\max_{x\in K}\ip{x}{u}$, where $\ip{\cdot}{\cdot}$ denotes
the standard inner product on $\R^n$.
For $x\in K$ and $u\in\Sph$, write
\[
d_K(x,u)=h_K(u)-\ip{x}{u}
\]
for the distance from $x$ to the supporting hyperplane of $K$ with
outer unit normal $u$.

As usual, write $\mathcal H^j$ for the $j$-dimensional Hausdorff measure and
$\vol_j$ for its restriction to any $j$-dimensional affine subspace of
$\R^n$, with $\vol_0(\{x\})=1$.
Denote by $\omega_j$ the volume of the unit ball in $\R^j$, with
$\omega_0=1$, and let $c_j=2\omega_{j-1}/(j\omega_j)$ for $j\ge1$.
Write $\dd u$ for the spherical Lebesgue measure on $\Sph$, that is, the
restriction of $\mathcal H^{n-1}$ to $\Sph$. Thus,
$\mathcal H^{n-1}(\Sph)=n\omega_n$.

For $K\in\Kc$, let $\partial'K$ denote the set of points $x\in\partial K$
at which the outer unit normal $\nu_K(x)$ is unique. Then, $\mathcal
H^{n-1}(\partial K\setminus\partial'K)=0$.
The \emph{surface area measure}
$S_{n-1}(K,\cdot)$ of $K$ is defined by
\[
S_{n-1}(K,\Omega)
=\mathcal H^{n-1}\bigl(\{x\in\partial'K:\nu_K(x)\in\Omega\}\bigr)
\]
for every Borel set $\Omega\subseteq\Sph$ (see~\cite{Aleksandrov37,FJ}).

For $K\in\Cc$ and $t>0$, the outer parallel body $K+tB$ has nonempty
interior. By the local Steiner formula (see~\cite{FJ,Schneider}), we have
\begin{equation}\label{eq:parallel}
	S_{n-1}(K+tB,\Omega)
	=\sum_{i=0}^{n-1}\binom{n-1}{i}t^{n-1-i}S_i(K,\Omega)
\end{equation}
for every Borel set $\Omega\subseteq\Sph$. Here $S_i(K,\cdot)$,
$0\le i\le n-1$, is the \emph{$i$th area measure} of $K$. It is a
finite nonnegative Borel measure on $\Sph$ and is $i$-homogeneous
in $K$. Note that
\[
\dd S_0(K,u)=\dd u,\qquad \dd S_i(tB,u)=t^i\dd u,\quad t>0.
\]

The $i$th area measure also arises in the first variation of
quermassintegrals. Let $W_j$ denote the $j$th quermassintegral.
For $K,L\in\Cc$ and $0\le i\le n-1$, we have (see~\cite[(5.6)]{HYZ})
\[
\left.\frac{\mathrm d}{\mathrm dt}\right|_{t=0^+}W_{n-i-1}(K+tL)
=\frac{i+1}{n}\int_{\Sph}h_L(u)\dd S_i(K,u).
\]
When $i=n-1$, this reduces to the first variation formula for volume.
It is interesting that the \mbox{$\mathfrak{p}$-capacitary} measure also arises in the first
variation of electrostatic $\mathfrak{p}$-capacity. For the associated
$L_p$ Minkowski problem, please refer to ~\cite{LX2021,LXX2024,ZX2020}, etc.

Suppose $K\in\Kc$ has $C^2$ boundary and positive Gauss curvature.
For $u\in\Sph$, let $r_1(u),\ldots,r_{n-1}(u)$ be the principal radii
of curvature at the unique point of $\partial K$ with outer unit normal
$u$. Then  $S_i(K,\cdot)$, $1\le i\le n-1$,  has the continuous density
(see~\cite[Section~5.1.3]{HYZ})
\[
\frac{\dd S_i(K,u)}{\dd u}
=\binom{n-1}{i}^{-1}
\sum_{1\le j_1<\cdots<j_i\le n-1}r_{j_1}(u)\cdots r_{j_i}(u).
\]
If $i=1$, this density is the arithmetic mean of the principal radii
of curvature; If $i=n-1$, it is indeed the reciprocal of the Gauss curvature.

\begin{cmproblem}
	Suppose $\mu$ is a finite nonnegative Borel measure on $\Sph$ and
	$1\le i\le n-1$. Under what necessary and sufficient conditions on
	$\mu$ does there exist a convex body $K\in\Kc$ such that
	\begin{equation}\label{eq:problem}
		S_i(K,\cdot)=\mu\,?
	\end{equation}
\end{cmproblem}

Suppose $\dd\mu=f\dd u$, where $f$ is smooth and positive on $\Sph$.
For convex bodies with $C^2$ boundary and positive Gauss curvature,
\eqref{eq:problem} is equivalent to the Hessian equation
(see~\cite{GM,HYZ})
\[
\sigma_i\bigl(\nabla_{\mathbb S}^2h+h\,\mathrm{Id}\bigr)=f
\quad\text{on }\Sph,
\]
where $h$ is the support function of $K$, $\nabla_{\mathbb S}^2h$ is
its spherical Hessian, and $\sigma_i$ is the $i$th elementary symmetric
function of the eigenvalues, normalized by $\sigma_i(\mathrm{Id})=1$.

\begingroup
\advance\parskip by 0pt plus 3pt
For $i=n-1$, \eqref{eq:problem} is the classical Minkowski problem.
Minkowski~\cite{Minkowski,Minkowski03} solved the discrete and continuous
cases. The general case was solved independently by
Aleksandrov~\cite{Aleksandrov} and Fenchel and Jessen~\cite{FJ}. Aleksandrov used a variational method,
while Fenchel and Jessen used approximation and the Blaschke selection
theorem. A finite nonnegative Borel measure $\mu$ on $\Sph$ is the
surface area measure of a convex body if and only if it is not
concentrated on any closed hemisphere and has its centroid at the
origin. Such a body is unique up to translation.

In this case the Hessian equation reduces to the
Monge--Amp\`ere equation on $\Sph$. For regularity results, see
Lewy~\cite{Lewy}, Nirenberg~\cite{Nirenberg},
Pogorelov~\cite{Pogorelov52,Pogorelov71,Pogorelov78}, Cheng and
Yau~\cite{CY}, and Caffarelli~\cite{CaffarelliSC,CaffarelliWP}.
In particular, if $S_{n-1}(K,\cdot)$ has a positive $C^\alpha$ density
for some $0<\alpha<1$, then $K$ has $C^{2,\alpha}$ boundary and
positive Gauss curvature (see~\cite[Section~5.2.4]{HYZ}).

For $i=1$, \eqref{eq:problem} is the classical  Christoffel problem. In 1865,
Christoffel~\cite{Christoffel} studied the problem of determining a
smooth convex surface in $\R^3$ from the sum of its principal radii of curvature
as a function of the outer unit normal. With our normalization, this
sum is twice the density of $S_1(K,\cdot)$ with respect to $\dd u$.
In arbitrary dimensions, the corresponding equation on $\Sph$ is
linear and elliptic. The main difficulty is to determine when a
solution is the support function of a convex body.

Firey~\cite{Firey67} solved the Christoffel problem under certain
smoothness assumptions. The general case was solved independently by
Firey~\cite{Firey68} and Berg~\cite{Berg}. For polytopes,
Schneider~\cite{Schneider77} obtained more explicit necessary and
sufficient conditions. Goodey and Weil~\cite{GW} studied the case of
even measures and origin-symmetric convex bodies by means of the
spherical Radon transform. Grinberg and Zhang~\cite{GZ} gave a short
proof of the Christoffel criterion using spherical convolutions, while
Goodey, Yaskin and Yaskina~\cite{GYY} used the Fourier transform. For positive Lipschitz
densities, Li, Wan and Wang~\cite{LWW} obtained necessary and sufficient
conditions for solvability using the fundamental solution of the
Laplace equation.

For $2\le i\le n-2$, uniqueness up to translation follows from the
equality case of the Brunn--Minkowski inequality for quermassintegrals.
The main difficulty lies in characterizing the $i$th area measures
of convex bodies.
In 1938, Aleksandrov~\cite[p.~40]{Aleksandrov} showed that the centroid
condition alone does not suffice, even for strictly positive analytic
densities. For $0<\alpha<1$, Zhang~\cite{Zhang} established local
solvability near origin-symmetric convex bodies with $C^{2,\alpha}$
boundary and positive Gauss curvature.

In 2003, Guan and Ma~\cite{GM} used the continuity method and a
constant rank theorem to obtain sufficient conditions for existence
and regularity. Sheng, Trudinger and Wang~\cite[Section~4]{STW}
showed that the additional homotopy condition in~\cite{GM} follows
from the other assumptions. In particular,
if $\mu$ has its centroid at the origin and a smooth positive density
$f$ such that $f^{-1/i}$ is a support function, then \eqref{eq:problem}
has a smooth, strictly convex solution. Bryan, Ivaki and
Scheuer~\cite{BIS} gave another proof using a fully nonlinear curvature
flow and an approximation argument.

For bodies of revolution, Firey~\cite{Firey70} obtained necessary and
sufficient conditions for solvability under suitable smoothness
assumptions. These assumptions were independently removed by Brauner,
Hofst\"atter and Ortega-Moreno~\cite{BHO} and Mussnig and Ulivelli~\cite{MU}.

In this paper, we \emph{fully} characterize the $i$th area measures of convex bodies
for $1\le i\le n-1$. The main condition is a \emph{new} geometric inequality
involving the prescribed measure and an arbitrary \emph{simple polytope}.
No symmetry or regularity assumption on $\mu$ is required.

For a finite nonnegative Borel measure $\mu$ on $\Sph$, write
$|\mu|=\mu(\Sph)$. The measure $\mu$ is said to satisfy the \emph{hemisphere
condition}, if it is not concentrated on any closed hemisphere.
\par\endgroup

Assume $1\le i\le n-1$. For $|\mu|>0$ and $K\in\Cc$, write
\[
\bar\mu=\frac{\mu}{|\mu|},\qquad
\varphi(K)=\int_{\Sph}h_K(u)\dd\bar\mu(u).
\]
\noindent Assume $S_i(K,\Sph)>0$, write
\[
\probS{i}(K,\cdot)=\frac{S_i(K,\cdot)}{S_i(K,\Sph)},\qquad
\Mean{i}(K)=\int_{\Sph}h_K(u)\dd\probS{i}(K,u).
\]

A polytope $P\in\Kc$ is called \emph{simple}, if exactly $n$ facets meet
at each vertex. Let $P$ be a simple polytope with facets $F_1,\ldots,F_m$
and corresponding outer unit normals $u_1,\ldots,u_m$.
For $u\in\Sph$, write
$
F=F(P,u)=\{x\in P:\ip{x}{u}=h_P(u)\}
$
for the face of $P$ exposed by $u$, and let $I(F)=\{k:F\subseteq F_k\}$.
Then there exist unique positive coefficients
$\alpha_k(u)$, $k\in I(F)$, such that
\begin{equation}\label{eq:resolve}
	u=\sum_{k\in I(F)}\alpha_k(u)u_k.
\end{equation}
Otherwise, let $\alpha_k(u)=0$. By
Lemma~\ref{lem:cones} \textup{(\ref{it:resolution})}, each function
$u\mapsto\alpha_k(u)$ is bounded and Borel measurable on $\Sph$. For each facet $F_k$,
 define its \emph{weight}  by
\[
\weight_k=\int_{\Sph}\alpha_k(u)\dd\probS{i}(P,u).
\]
Then the weights $\weight_k$
depend on both $P$ and $i$. If $i=n-1$, $\weight_k$ is precisely the ratio of
the area of $F_k$ to the surface area of $P$.

Suppose $|\mu|>0$ and $\lambda\ge0$. A decomposition
$\bar\mu=\tau_1+\cdots+\tau_m$ into nonnegative Borel measures is
called \emph{admissible for $P$ with factor $\lambda$}, if for each
$1\le k\le m$,
\[
\int_{\Sph}u\dd\tau_k(u)=\lambda\weight_k u_k.
\]
For fixed $\mu$ and $i$, we call $\lambda$ an \emph{admissible factor}
for $P$, if such a decomposition exists.

Our main result is the following.

\begin{theorem}\label{thm:main}
	Suppose $1\le i\le n-1$ and $\mu$ is a finite nonnegative Borel measure
	on $\Sph$ which is not concentrated on any closed hemisphere. Then $\mu$
	is the $i$th area measure of a convex body, unique up to translation,
	if and only if the following conditions hold.
	\begin{cmconditions}
		\item[\cond{1}] $\displaystyle\int_{\Sph}u\dd\mu(u)=0$.
		\item[\cond{2}] $\displaystyle\int_{\Sph}|\ip{u}{e}|\dd\bar\mu(u)<c_{n-i}$
		for every $e\in\Sph$.
		\item[\cond{3}] For every simple polytope $P$ and every admissible
		factor $\lambda$ for $P$,
		\begin{equation}\label{eq:C3scalar}
			\varphi(P)-\lambda\Mean{i}(P)\ge\frac{(1-\lambda)^2}{2i}\,\varphi(P).
		\end{equation}
	\end{cmconditions}
\end{theorem}

Condition \cond{1} is the usual centroid condition. If it fails,
\cond{3} is vacuous since no admissible decomposition exists (see
Section~\ref{sec:splitting}). Under the hemisphere condition and
\cond{1}, there exists $K\in\Cc$ with $S_i(K,\cdot)=\mu$ if and only
if \cond{3} holds. For any such $K$, condition \cond{2} holds if and
only if $K$ has nonempty interior. For $n=4$ and $i=2$,
Example~\ref{ex:cube} shows that \cond{2} does not imply \cond{3},
even under the hemisphere condition and \cond{1}.

Condition \cond{3} has a simple geometric interpretation. Suppose
$\bar\mu=\tau_1+\cdots+\tau_m$ is an admissible decomposition for $P$
with factor $\lambda$. For $x\in P$ and $x_k\in F_k$, $1\le k\le m$,
inequality \eqref{eq:C3scalar} can be written as
\begin{equation}\label{eq:C3integral}
	\sum_{k=1}^m\int_{\Sph}d_P(x_k,u)\dd\tau_k(u)
	\ge\frac{(1-\lambda)^2}{2i}\int_{\Sph}d_P(x,u)\dd\bar\mu(u).
\end{equation}
Hence, \cond{3} compares two mean distances to the supporting hyperplanes
of $P$, one taken from the points $x_k\in F_k$ and the other from a
single point $x\in P$ (see Section~\ref{sec:splitting}).

We extend the variational method for the classical Minkowski problem
to intermediate area measures, as suggested in~\cite[Section~5.3.2]{HYZ}.
Under the hemisphere and centroid conditions, we approximate each
maximizer of the associated extremum problem by simple polytopes.
If \cond{3} holds, their largest admissible factors tend to one.
Consequently, a positive dilate of the maximizer has the prescribed
area measure. In \cond{3}, it suffices to consider rational simple
polytopes (Theorem~\ref{thm:tests}). For $1\le i\le n-2$, no uniform
bound can be imposed on the number of facets, even for strictly
positive polynomial densities (Theorem~\ref{thm:finite}).

From Theorem~\ref{thm:main}, we recover the solutions to the classical
Christoffel and Minkowski problems.
Let $\Delta_{\mathbb S}$ denote the nonpositive Laplace--Beltrami
operator on $\Sph$ and write
\[
\Box_n=\mathrm{Id}+\frac{1}{n-1}\Delta_{\mathbb S}.
\]
For $K\in\Cc$, we have $S_1(K,\cdot)=\Box_n h_K$ in the sense of
distributions (see \eqref{eq:weakfirst}). Suppose $\mu$ satisfies
\cond{1}. Then the equation $\Box_n h=\mu$
has a unique distributional solution $h_\mu$ whose first spherical
harmonic component vanishes (see Lemma~\ref{lem:inverse}).

\begin{corollary}[The Christoffel problem, $i=1$]\leavevmode\label{cor:christoffel}%
	Suppose $\mu$ is a finite nonnegative Borel measure on $\Sph$ which is
	not concentrated on any closed hemisphere. Then $\mu$ is the first area
	measure of a convex body, unique up to translation, if and only if
	the following conditions hold.
	\begin{cmconditions}
		\item[\cond{1}] $\displaystyle\int_{\Sph}u\dd\mu(u)=0$.
		\item[\condl{2}] $h_\mu$ has a continuous representative $g$ such that
		$g(e)+g(-e)>0$ for every $e\in\Sph$.
		\item[\condl{3}] The positively one-homogeneous extension of $g$
		to $\R^n$ is convex.
	\end{cmconditions}
\end{corollary}

Under the hemisphere condition and \cond{1}, condition \cond{3} for
$i=1$ is equivalent to $h_\mu=h_L$ in the sense of distributions for
some $L\in\Cc$. In this case, \cond{2} holds if and only if $L$ has
positive width in every direction.

\begin{corollary}[The Minkowski problem, $i=n-1$]\leavevmode\label{cor:minkowski}%
	Suppose $\mu$ is a finite nonnegative Borel measure on $\Sph$ which is
	not concentrated on any closed hemisphere. Then $\mu$ is the surface area
	measure of a convex body, unique up to translation, if and only if  \cond{1}  $\displaystyle\int_{\Sph}u\dd\mu(u)=0$.
\end{corollary}

This article is organized as follows.
Section~\ref{sec:prelim} contains the preliminaries.
In Section~\ref{sec:variational} we characterize the solutions of
\eqref{eq:problem} in $\Cc$ by means of an extremum problem.
Section~\ref{sec:polytopes} is devoted to simple polytopes and
admissible decompositions. The main results are proved in
Section~\ref{sec:proof}. In Section~\ref{sec:sharp} we study the class
of simple polytopes in \cond{3}.

\section{Preliminaries}\label{sec:prelim}

\subsection{Basic facts from convex geometry}\label{sec:basic}

We refer to Schneider~\cite{Schneider} for the basic facts of the
Brunn--Minkowski theory. For $K\in\Cc$, denote by $\dim K$ its affine
dimension. For $E\subseteq\R^n$, write $\Span E$ for its linear span
and $E-E=\{x-y:x,y\in E\}$.

We use the same notation $h_K$ for the support function of $K$ and
its restriction to $\Sph$. A function $h:\Sph\to\R$ is a support function if and only
if its positively one-homogeneous extension to $\R^n$ is convex.
Let $K,L\in\Cc$. Then $K\subseteq L$ if and only if $h_K\le h_L$.
For $s,t\ge0$ and $x\in\R^n$, the support functions of the Minkowski
combination $sK+tL$ and the translate $K+x$ are given by
\[
h_{sK+tL}(u)=sh_K(u)+th_L(u),\qquad
h_{K+x}(u)=h_K(u)+\ip{x}{u}
\]
for $u\in\R^n$.
The width of $K$ in the direction $u\in\Sph$ is $h_K(u)+h_K(-u)$.
Thus $K$ has nonempty interior if and only if it has positive width in
every direction.

The Hausdorff distance between $K$ and $L$ equals $\|h_K-h_L\|_\infty$,
where the supremum norm is taken on $\Sph$. For $u,v\in\R^n$, we have
\[
\|h_K\|_\infty=\max_{x\in K}|x|,\qquad
|h_K(u)-h_K(v)|\le\|h_K\|_\infty|u-v|.
\]
By the Blaschke selection theorem, the family
$\{K\in\Cc:K\subseteq RB\}$ is compact in the Hausdorff metric for
every $R>0$.

For $K\in\Cc$ and $0\le i\le n$, write
\[
\Area{i}(K)=nW_{n-i}(K)=nV(K[i],B[n-i]),
\]
where $V$ denotes mixed volume in $\R^n$, and $K[i]$ and $B[n-i]$
denote $i$ copies of $K$ and $n-i$ copies of $B$, respectively.
Arguments of multiplicity zero are omitted.
In particular, $\Area{0}(K)=n\omega_n=:\Area{0}$ and
$\Area{n}(K)=n\vol_n(K)$. By the properties of mixed volumes,
$\Area{i}$ is continuous, translation invariant, monotone under
inclusion and $i$-homogeneous.

For $K,L\in\Cc$ and $t>0$, by the integral formula for mixed volumes
(see~\cite{Aleksandrov39,Schneider}), we have
\[
nV((K+tB)[n-1],L)=\int_{\Sph}h_L(u)\dd S_{n-1}(K+tB,u).
\]
Expanding the left-hand side by multi-linearity and the right-hand
side by \eqref{eq:parallel}, comparing the coefficients of $t^{n-1-i}$,
it follows that for $0\le i\le n-1$,
\begin{equation}\label{eq:areamixed}
	nV(K[i],L,B[n-i-1])=\int_{\Sph}h_L(u)\dd S_i(K,u).
\end{equation}

 Taking $L=K$ in \eqref{eq:areamixed}, we obtain
\[
\Area{i+1}(K)=\int_{\Sph}h_K(u)\dd S_i(K,u).
\]
In \eqref{eq:areamixed}, taking  $L=B$ and  $L=\{x\}$ with any
$x\in\R^n$, respectively, since $h_{\{x\}}(u)=\ip{x}{u}$ and a mixed
volume vanishes if one of its arguments is a singleton, it follows that
\begin{equation}\label{eq:masscenter}
	S_i(K,\Sph)=\Area{i}(K),\qquad
	\int_{\Sph}u\dd S_i(K,u)=0.
\end{equation}

In particular, $\Area{n-1}(K)=\mathcal H^{n-1}(\partial K)$ for
$K\in\Kc$. By \eqref{eq:parallel}, $S_i(K,\cdot)$ is translation invariant
and covariant under orthogonal transformations.

For $K\in\Cc$ and $1\le i\le n$, define the \emph{$i$th mean radius}
of $K$ by
\[
\Radius{i}(K)=\big(\frac{\Area{i}(K)}{\Area{0}}\big)^{1/i}
=\big(\frac{W_{n-i}(K)}{\omega_n}\big)^{1/i}.
\]
Thus $\Radius{i}(tK)=t\Radius{i}(K)$ and $\Radius{i}(tB)=t$ for
$t>0$.

Let $G_{n,i}$ be the Grassmannian of $i$-dimensional linear
subspaces of $\R^n$ with its rotation-invariant probability measure
$\dd\xi$. For $\xi\in G_{n,i}$, write $K|\xi$ for the orthogonal
projection of $K$ onto $\xi$. By the classical Kubota formula,
\[
\Radius{i}(K)=\big(\frac{1}{\omega_i}
\int_{G_{n,i}}\vol_i(K|\xi)\dd\xi\big)^{1/i}.
\]

In particular, $\Radius{1}(K)$ is half the mean width of $K$ and
$\Radius{n}(K)$ is its volume radius. If $\dim K<i$, then
$\vol_i(K|\xi)=0$ for every $\xi\in G_{n,i}$. If $\dim K\ge i$, then
$K$ contains an $i$-dimensional ball of positive radius. Let
$\xi_0\in G_{n,i}$ be parallel to its affine hull. Then
$\vol_i(K|\xi_0)>0$ and by continuity, the same holds in a
neighborhood of $\xi_0$.

Since $\dd\xi$ has full support, it follows
from the Kubota formula that
\begin{equation}\label{eq:dim}
	\Radius{i}(K)>0\quad\Longleftrightarrow\quad
	\Area{i}(K)>0\quad\Longleftrightarrow\quad\dim K\ge i.
\end{equation}

For $K,L\in\Cc$, $1\le i\le n$ and $0\le t\le1$, the Brunn--Minkowski
inequality for quermassintegrals (see~\cite[Chapter~7]{Schneider})
states that
\[
\Radius{i}\big((1-t)K+tL\big)
\ge(1-t)\Radius{i}(K)+t\Radius{i}(L).
\]
For sets of lower dimension, the inequality follows by applying it
to $K+\varepsilon B$ and $L+\varepsilon B$ and letting
$\varepsilon\to0^+$. For $i=1$, equality always holds by the
multilinearity of mixed volume.
If $K,L\in\Kc$, $2\le i\le n$ and $0<t<1$, equality holds if and only
if $K$ and $L$ are homothetic, that is, $K=aL+x$ for some $a>0$ and
$x\in\R^n$.

Suppose $\mu$ is a finite nonnegative Borel measure on $\Sph$ with
$|\mu|>0$. The functional $\varphi$ defined in Section~\ref{sec:intro}
is continuous in the Hausdorff metric, monotone under inclusion,
positively homogeneous and additive under Minkowski addition.
If $\mu$ satisfies \cond{1}, then
$\varphi$ is translation invariant. In this case, for $L\in\Cc$ and
$x\in L$, we have
\[
\varphi(L)=\varphi(L-x)=\int_{\Sph}d_L(x,u)\dd\bar\mu(u).
\]
Taking $x$ in the interior of $L$, we see that $\varphi(L)>0$ for
every $L\in\Kc$.

Suppose $1\le i\le n-1$ and $K\in\Cc$. By \eqref{eq:masscenter} and
\eqref{eq:dim}, $S_i(K,\cdot)\ne0$ if and only if $\dim K\ge i$.
In this case, $\probS{i}(K,\cdot)=S_i(K,\cdot)/\Area{i}(K)$ is a
probability measure with vanishing first moment. For such $K$ and
$L\in\Cc$, define
\[
\Mean{i}(K,L)=\int_{\Sph}h_L(u)\dd\probS{i}(K,u)
=\frac{nV(K[i],L,B[n-i-1])}{\Area{i}(K)},
\]
where the last equality follows from \eqref{eq:areamixed}.
In particular, $\Mean{i}(K,B)=1$.

The functional $L\mapsto\Mean{i}(K,L)$
is additive under Minkowski addition, positively homogeneous and
translation invariant. The last property follows from \eqref{eq:masscenter}.
Moreover,
\begin{equation}\label{eq:Hi}
	\Mean{i}(K)=\Mean{i}(K,K)=\frac{\Area{i+1}(K)}{\Area{i}(K)}
	=\frac{\Radius{i+1}(K)^{i+1}}{\Radius{i}(K)^i}.
\end{equation}

For $\dim K\ge i$, it follows from \eqref{eq:dim} and \eqref{eq:Hi}
that $\Mean{i}(K)>0$ if and only if $\dim K\ge i+1$.
For $t>0$ and $x\in\R^n$, we have
\[
\probS{i}(tK+x,\cdot)=\probS{i}(K,\cdot),\qquad
\Mean{i}(tK+x)=t\Mean{i}(K).
\]

\subsection{Some necessary conditions}\label{sec:projection}

Throughout this subsection, assume  $1\le i\le n-1$. We show that the
$i$th area measure of every convex body satisfies the hemisphere
condition, \cond{1} and \cond{2}. Moreover, if $\mu=S_i(L,\cdot)\ne0$
for some $L\in\Cc$, then $\mu$ satisfies \cond{2} if and only if $L$
has nonempty interior.

For $e\in\Sph$, write $I_e=[-e,e]$ and let $e^\perp$ denote the
orthogonal complement of $\Span\{e\}$. Since $h_{I_e}(u)=|\ip{u}{e}|$,
condition \cond{2} in Theorem~\ref{thm:main} can be rewritten as for every $e\in\Sph$,
\[
\varphi(I_e)=\int_{\Sph}|\ip{u}{e}|\dd\bar\mu(u)<c_{n-i}.\]

The following lemma is the hyperplane case of a result of
B\"or\"oczky and Hug~\cite[Lemma~3.1]{BH}.

\begin{lemma}\label{lem:projineq}
	Suppose $L\in\Cc$ and $\xi\in G_{n,n-1}$. Then
	$
	\Area{i}(L|\xi)\le\Area{i}(L),$
	where both sides are evaluated in $\R^n$. If $\Area{i}(L)>0$,
	equality holds if and only if $L$ is contained in a translate of
	$\xi$.
\end{lemma}

The following lemma expresses $\Mean{i}(L,I_e)$ in terms of the orthogonal projection
of $L$ onto $e^\perp$.

\begin{lemma}\label{lem:projection}
	Suppose $L\in\Cc$ and $\Area{i}(L)>0$. Then for every $e\in\Sph$,
	\[
	\Mean{i}(L,I_e)=c_{n-i}\frac{\Area{i}(L|e^\perp)}{\Area{i}(L)}
	\le c_{n-i},
	\]
	with equality if and only if $L$ is contained in a translate of
	$e^\perp$. The inequality is strict for every $e\in\Sph$ if and
	only if $L$ has nonempty interior. In this case, $\Mean{i}(L,I_e)>0$
	for every $e\in\Sph$.
\end{lemma}

\begin{proof}
	Fix $e\in\Sph$ and let $\xi=e^\perp$ and $B_\xi=B\cap\xi$.
	For $t>0$, we have $(L+tB)|\xi=(L|\xi)+tB_\xi$.
	By Cauchy's projection formula, we obtain
	\[
	\vol_{n-1}\big((L|\xi)+tB_\xi\big)
	=\frac12\int_{\Sph}|\ip{u}{e}|\dd S_{n-1}(L+tB,u).
	\]

	For $-1\le s\le1$, the section of $(L|\xi)+tB$ by $\xi+tse$
	is a translate of $(L|\xi)+t\sqrt{1-s^2}B_\xi$.
	By Fubini's theorem, we obtain
	\[
	\vol_n\big((L|\xi)+tB\big)
	=t\int_{-1}^1\vol_{n-1}\big((L|\xi)+t\sqrt{1-s^2}B_\xi\big)\dd s.
	\]
	We expand the left-hand side by Steiner's formula. For $-1<s<1$, we
	apply the preceding projection formula with $t\sqrt{1-s^2}$ in place
	of $t$ and then use \eqref{eq:parallel}. Comparing the coefficients of
	$t^{n-i}$ on both sides, we obtain
	\[
	\frac{1}{n}\binom{n}{i}\Area{i}(L|\xi)
	=\binom{n-1}{i}\frac{\omega_{n-i}}{2\omega_{n-i-1}}
	\Area{i}(L)\Mean{i}(L,I_e),
	\]
	where we have used
	\[
	\int_{-1}^1(1-s^2)^{\frac{n-i-1}{2}}\dd s
	=\frac{\omega_{n-i}}{\omega_{n-i-1}}.
	\]
	Since $(n-i)\binom{n}{i}=n\binom{n-1}{i}$, we obtain the desired
	identity by the definition of $c_{n-i}$.
	The inequality and its equality condition follow from
	Lemma~\ref{lem:projineq}.

	If $L$ has empty interior, then $L$ is contained in a translate of
	$e^\perp$ for some $e\in\Sph$. Hence equality holds for this $e$.
	Otherwise, the inequality is strict for every $e\in\Sph$, and
	$\dim(L|e^\perp)=n-1\ge i$. Thus $\Area{i}(L|e^\perp)>0$ by
	\eqref{eq:dim}, and consequently $\Mean{i}(L,I_e)>0$.
\end{proof}

Suppose $\mu$ is a finite nonnegative Borel measure on $\Sph$ with
$|\mu|>0$. If $\mu$ satisfies \cond{1} and is concentrated on a closed
hemisphere with pole $e$, then
\[
\varphi(I_e)=\int_{\Sph}|\ip{u}{e}|\dd\bar\mu(u)
=\int_{\Sph}\ip{u}{e}\dd\bar\mu(u)=0.
\]
Conversely, if $\varphi(I_e)=0$, then $\mu$ is concentrated on
$\Sph\cap e^\perp$. Thus, under \cond{1},
\begin{equation}\label{eq:hemisphere}
	\mu\text{ satisfies the hemisphere condition}
	\quad\Longleftrightarrow\quad
	\varphi(I_e)>0\quad\text{for every }e\in\Sph.
\end{equation}

\begin{corollary}\label{cor:projection}
	Suppose $\mu$ is a finite nonnegative Borel measure on $\Sph$
	with $|\mu|>0$.
	\begin{lemmaparts}
		\item\label{it:interior} If $\bar\mu=\probS{i}(L,\cdot)$ for some $L\in\Cc$ with
		$\Area{i}(L)>0$, then $\mu$ satisfies \cond{2} if and only if $L$ has
		nonempty interior.
		\item\label{it:hemisphere} If $\mu=S_i(K,\cdot)$ for some $K\in\Kc$,
		then $\mu$ satisfies the hemisphere condition, \cond{1} and \cond{2}.
	\end{lemmaparts}
\end{corollary}

\begin{proof}
	\textup{(\ref{it:interior})} Since $\bar\mu=\probS{i}(L,\cdot)$, we have
	\[
	\varphi(I_e)
	=\int_{\Sph}|\ip{u}{e}|\dd\probS{i}(L,u)
	=\Mean{i}(L,I_e)
	\]
	for every $e\in\Sph$. By Lemma~\ref{lem:projection},
	$\varphi(I_e)<c_{n-i}$ for every $e\in\Sph$ if and only if $L$ has
	nonempty interior. This proves \textup{(\ref{it:interior})}.

	\textup{(\ref{it:hemisphere})} By \eqref{eq:masscenter}, we have
	\[
	|\mu|=\Area{i}(K),\qquad
	\int_{\Sph}u\dd\mu(u)=0.
	\]
	Thus $\mu$ satisfies \cond{1} and $\bar\mu=\probS{i}(K,\cdot)$.
	Since $K$ has nonempty interior, it follows from
	\textup{(\ref{it:interior})} that $\mu$ satisfies \cond{2}.
	Moreover, by Lemma~\ref{lem:projection},
	$\varphi(I_e)=\Mean{i}(K,I_e)>0$
	for every $e\in\Sph$. Hence $\mu$ satisfies the hemisphere condition
	by \eqref{eq:hemisphere}.
\end{proof}

\subsection{Smooth support functions}\label{sec:smooth}

For $f\in C^2(\Sph)$ and $u\in\Sph$, write
\[
Q(f,u)=\nabla_{\mathbb S}^2f(u)+f(u)\mathrm{Id}_{u^\perp},
\]
where the spherical Hessian $\nabla_{\mathbb S}^2f(u)$ is regarded
as a self-adjoint operator on $T_u\Sph=u^\perp$.

If $Q(f,u)$ is positive definite for every $u\in\Sph$, then $f=h_L$
on $\Sph$ for some $L\in\Kc$ with $C^2$ boundary and positive Gauss
curvature~\cite{CHG}. The eigenvalues of $Q(f,u)$ are the principal
radii of curvature at the unique point of $\partial L$ with outer unit
normal $u$~\cite{Schneider}. By the density formula in
Section~\ref{sec:intro} (see~\cite{HYZ}) and the identity
$\Delta_{\mathbb S}f=\operatorname{tr}(\nabla_{\mathbb S}^2f)$, we have
\[
\frac{\dd S_1(L,u)}{\dd u}
=\sigma_1(Q(f,u))
=\frac{\operatorname{tr}Q(f,u)}{n-1}
=\Box_n f(u).
\]

Suppose $f\in C^2(\Sph)$. Since $Q(f,\cdot)$ is continuous on the
compact set $\Sph$, its eigenvalues are uniformly bounded in absolute
value by some $M>0$. For $s>M$, the operators
\[
Q(s\pm f,u)=s\mathrm{Id}_{u^\perp}\pm Q(f,u)
\]
are positive definite for every $u\in\Sph$. Thus both $s+f$ and $s-f$
are support functions.

\begin{lemma}\label{lem:testing}
	Suppose $\tau_1$ and $\tau_2$ are Borel probability measures on
	$\Sph$. If
	\[
	\int_{\Sph}h_L(u)\dd\tau_1(u)\le\int_{\Sph}h_L(u)\dd\tau_2(u)
	\]
	for every $L\in\Cc$, then $\tau_1=\tau_2$.
\end{lemma}

\begin{proof}
	Fix $f\in C^2(\Sph)$. As shown above, both $s+f$ and $s-f$ are support
	functions for all sufficiently large $s>0$. By assumption,
	\[
	\int_{\Sph}(s\pm f)\dd\tau_1
	\le\int_{\Sph}(s\pm f)\dd\tau_2.
	\]
	Since $\tau_1$ and $\tau_2$ have the same total mass, the two
	choices of sign yield
	\[
	\int_{\Sph}f\dd\tau_1=\int_{\Sph}f\dd\tau_2.
	\]
	By uniform density, the equality extends from $C^2(\Sph)$ to
	$C(\Sph)$. Hence $\tau_1=\tau_2$.
\end{proof}

\section{An extremum problem}\label{sec:variational}

Throughout this section, fix $1\le i\le n-1$ and suppose that $\mu$
is a finite nonnegative Borel measure on $\Sph$ satisfying \cond{1} and
the hemisphere condition.

Let
\[
\mathcal L_\mu=\{L\in\Cc:o\in L,\ \varphi(L)=1\}.
\]
The restriction $o\in L$ entails no loss of generality, since both
$\varphi$ and $\Radius{i+1}$ are translation invariant. Here $L$ need
not have nonempty interior.
In view of the first variation formula in Section~\ref{sec:intro},
we consider the following problem.

\begin{extremumproblem}
	Find $C\in\mathcal L_\mu$ such that
	\begin{equation}\label{eq:extremalproblem}
		\Radius{i+1}(C)=\rho:=\sup_{L\in\mathcal L_\mu}\Radius{i+1}(L).
	\end{equation}
\end{extremumproblem}

Denote the set of maximizers in~\eqref{eq:extremalproblem} by
\[
\Mcal=\{C\in\mathcal L_\mu:\Radius{i+1}(C)=\rho\}.
\]

\begin{lemma}\label{lem:maximizers}
	The sets $\mathcal L_\mu$ and $\Mcal$ are nonempty and compact in
	the Hausdorff metric. Moreover, $1\le\rho<\infty$ and
	$\varphi(L)>0$ for every nonsingleton $L\in\Cc$.
	For every $L\in\Cc$,
	$
	\Radius{i+1}(L)\le\rho\,\varphi(L).
	$
\end{lemma}

\begin{proof}
	Since $\varphi(B)=1$, we have $B\in\mathcal L_\mu$ and
	$\rho\ge\Radius{i+1}(B)=1$.

	For $e\in\Sph$, the segment $[o,e]$ is a translate of $\frac12 I_e$,
	and hence $\varphi([o,e])=\frac12\varphi(I_e)$. By
	\eqref{eq:hemisphere}, the continuity of $\varphi$ and the
	compactness of $\Sph$, we obtain
	\[
	\kappa_\mu:=\min_{e\in\Sph}\varphi([o,e])
	=\frac12\min_{e\in\Sph}\int_{\Sph}|\ip{u}{e}|\dd\bar\mu(u)>0.
	\]

	Suppose $L\in\Cc$ contains $o$. Let $a=\|h_L\|_\infty$ and choose
	$e\in\Sph$ such that $ae\in L$. Since $[o,ae]\subseteq L\subseteq aB$
	and $\varphi(B)=1$, by the monotonicity and homogeneity of $\varphi$,
	we obtain
	\begin{equation}\label{eq:radius}
		\kappa_\mu\|h_L\|_\infty\le\varphi(L)\le\|h_L\|_\infty.
	\end{equation}
	Thus $L\subseteq\kappa_\mu^{-1}B$ for every $L\in\mathcal L_\mu$.
	Since the conditions $o\in L$ and $\varphi(L)=1$ are preserved
	under Hausdorff convergence, $\mathcal L_\mu$ is compact by the
	Blaschke selection theorem. By the continuity of $\Radius{i+1}$,
	the supremum in \eqref{eq:extremalproblem} is attained and $\Mcal$
	is compact. Moreover,
	\[
	\rho\le\Radius{i+1}(\kappa_\mu^{-1}B)=\kappa_\mu^{-1}.
	\]

	Suppose $L\in\Cc$ is not a singleton. For $x\in L$, by translation
	invariance and \eqref{eq:radius}, we have
	\[
	\varphi(L)=\varphi(L-x)\ge\kappa_\mu\|h_{L-x}\|_\infty>0.
	\]
	Since $(L-x)/\varphi(L)\in\mathcal L_\mu$, it follows from
	\eqref{eq:extremalproblem} that
	\[
	\frac{\Radius{i+1}(L)}{\varphi(L)}
	=\Radius{i+1}\left(\frac{L-x}{\varphi(L)}\right)\le\rho.
	\]
	If $L$ is a singleton, both $\Radius{i+1}(L)$ and $\varphi(L)$
	vanish. This completes the proof.
\end{proof}

We next characterize the maximizers in \eqref{eq:extremalproblem}.
For $K,L\in\Cc$ with $\Radius{i+1}(K)>0$, we have
\begin{equation}\label{eq:lowerder}
	\frac{\Radius{i+1}(L)}{\Radius{i+1}(K)}
	\le\lim_{t\to0^+}
	\frac{\Radius{i+1}(K+tL)-\Radius{i+1}(K)}{t\,\Radius{i+1}(K)}
	=\frac{\Mean{i}(K,L)}{\Mean{i}(K)}.
\end{equation}
Indeed, by \eqref{eq:dim} and \eqref{eq:Hi}, $\Area{i}(K)>0$ and
$\Mean{i}(K)>0$. By the Brunn--Minkowski inequality and the homogeneity
of $\Radius{i+1}$, we have
$
\Radius{i+1}(K+tL)\ge\Radius{i+1}(K)+t\Radius{i+1}(L)
$
for $t>0$. Thus the inequality in \eqref{eq:lowerder} follows.
By multi-linearity and \eqref{eq:areamixed}, we have
\[
\left.\frac{\mathrm d}{\mathrm dt}\right|_{t=0^+}\Area{i+1}(K+tL)
=(i+1)\Area{i}(K)\Mean{i}(K,L).
\]
Since $\Area{i+1}=\Area{0}\Radius{i+1}^{i+1}$, by the chain rule, we have
\[
\Area{0}\Radius{i+1}(K)^i
\left.\frac{\mathrm d}{\mathrm dt}\right|_{t=0^+}\Radius{i+1}(K+tL)
=\Area{i}(K)\Mean{i}(K,L).
\]
Dividing both sides by $\Area{i+1}(K)$ and using \eqref{eq:Hi}, we obtain
the equality in \eqref{eq:lowerder}.

\begin{lemma}\label{lem:variation}
	The following assertions hold.
	\begin{lemmaparts}
		\item\label{it:maxcriterion} Suppose $C\in\mathcal L_\mu$ and
		$\Radius{i+1}(C)>0$. Then $C\in\Mcal$ if and only if for every $L\in\Cc$,
		\begin{equation}\label{eq:maxcriterion}
			\Mean{i}(C,L)\le\Mean{i}(C)\varphi(L)
		\end{equation}
		\item\label{it:maxequality} The functional $\Mean{i}$ is constant on
		$\Mcal$. Moreover, for every $C\in\Mcal$,
		$
		\Mean{i}(C)\ge1
		$
		with equality  if and only if $\probS{i}(C,\cdot)=\bar\mu$.
	\end{lemmaparts}
\end{lemma}

\begin{proof}
	\textup{(\ref{it:maxcriterion})} Suppose $C\in\Mcal$. Since
	$\Radius{i+1}(C)=\rho$ and $\varphi(C)=1$, by
	Lemma~\ref{lem:maximizers}, we have
	\[
	\Radius{i+1}(C+tL)\le\rho\,\varphi(C+tL)
	=\Radius{i+1}(C)\big(1+t\varphi(L)\big)
	\]
	for every $L\in\Cc$ and $t>0$. We subtract $\Radius{i+1}(C)$ and
	divide by $t\Radius{i+1}(C)$. Letting $t\to0^+$ and using
	\eqref{eq:lowerder}, we obtain \eqref{eq:maxcriterion}.

	Conversely, suppose that \eqref{eq:maxcriterion} holds. For every
	$L\in\mathcal L_\mu$, by \eqref{eq:lowerder} and \eqref{eq:maxcriterion},
	we have
	\[
	\frac{\Radius{i+1}(L)}{\Radius{i+1}(C)}
	\le\frac{\Mean{i}(C,L)}{\Mean{i}(C)}\le\varphi(L)=1.
	\]
	Thus $\Radius{i+1}(C)=\rho$, and hence $C\in\Mcal$.

	\textup{(\ref{it:maxequality})} Suppose $C,D\in\Mcal$.
	By \eqref{eq:lowerder} and \eqref{eq:maxcriterion}, we have
	\[
	1=\frac{\Radius{i+1}(D)}{\Radius{i+1}(C)}
	\le\frac{\Mean{i}(C,D)}{\Mean{i}(C)}
	\le\varphi(D)=1.
	\]
	Thus $\Mean{i}(C,D)=\Mean{i}(C)$. Since $\Mean{i}(C,B)=1$, by
	\eqref{eq:lowerder} with $K=C$ and $L=D+tB$, we obtain
	\[
	\frac{\Radius{i+1}(D+tB)-\rho}{t\rho}
	\le\frac{\Mean{i}(C,D+tB)-\Mean{i}(C,D)}{t\Mean{i}(C)}
	=\frac1{\Mean{i}(C)}
	\]
	for $t>0$. Letting $t\to0^+$ and applying \eqref{eq:lowerder}
	with $K=D$ and $L=B$, we obtain
	\[
	\frac1{\Mean{i}(D)}\le\frac1{\Mean{i}(C)}.
	\]
	Interchanging $C$ and $D$, we obtain $\Mean{i}(C)=\Mean{i}(D)$.

	Taking $L=B$ in \eqref{eq:maxcriterion} and using
	$\Mean{i}(C,B)=\varphi(B)=1$, we obtain $\Mean{i}(C)\ge1$. If equality
	holds, \eqref{eq:maxcriterion} reduces to
	\[
	\int_{\Sph}h_L(u)\dd\probS{i}(C,u)
	\le\int_{\Sph}h_L(u)\dd\bar\mu(u)
	\]
	for every $L\in\Cc$. By Lemma 2.4, $\bar S_i(C,\cdot)=\bar\mu$.
	Conversely, this implies $\Phi_i(C)=\varphi(C)=1$.
\end{proof}

The following lemma relates the maximizers in \eqref{eq:extremalproblem}
to the solutions of \eqref{eq:problem} in $\Cc$.

\begin{lemma}\label{lem:extremal}
	Suppose $C$ is a maximizer in \eqref{eq:extremalproblem}.
	Then \eqref{eq:problem} has a solution in $\Cc$ if and only if
	$\Mean{i}(C)=1.$ In this case,
	\[
	K=\left(\frac{|\mu|}{\Area{0}\rho^{i+1}}\right)^{1/i}C
	\]
	is a solution of \eqref{eq:problem}. As $C$ ranges over $\Mcal$,
	every solution of \eqref{eq:problem} in $\Cc$ is obtained in this
	way, up to translation.
\end{lemma}

\begin{proof}
	Suppose $\Mean{i}(C)=1$. By
	Lemma~\ref{lem:variation}\textup{(\ref{it:maxequality})},
	$\probS{i}(C,\cdot)=\bar\mu$. By \eqref{eq:Hi} and
	$\Radius{i+1}(C)=\rho$, we have
	\[
	\Area{i}(C)=\Area{i+1}(C)=\Area{0}\rho^{i+1}.
	\]
	Thus, by the $i$-homogeneity of $S_i$, we obtain
	\[
	S_i(tC,\cdot)=t^i\Area{i}(C)\bar\mu=t^i\Area{0}\rho^{i+1}\bar\mu
	\]
	for $t>0$. Hence $tC$ satisfies \eqref{eq:problem} if and only if
	$t^i\Area{0}\rho^{i+1}=|\mu|$.

	Conversely, suppose $K\in\Cc$ satisfies \eqref{eq:problem}.
	By \eqref{eq:masscenter} and \eqref{eq:dim}, $\Area{i}(K)=|\mu|>0$
	and \mbox{$\dim K\ge i$}. Since $i\ge1$, $K$ is not a singleton.
	Thus, by Lemma~\ref{lem:maximizers} and $\probS{i}(K,\cdot)=\bar\mu$,
	\[
	\Mean{i}(K)=\varphi(K)>0.
	\]
	By \eqref{eq:Hi}, $\Area{i+1}(K)>0$, and hence $\Radius{i+1}(K)>0$.

	For $x\in K$, let $D=(K-x)/\varphi(K)$. Then $D\in\mathcal L_\mu$
	and $\Radius{i+1}(D)>0$. By Section~\ref{sec:basic},
	\[
	\probS{i}(D,\cdot)=\probS{i}(K,\cdot)=\bar\mu,\qquad
	\Mean{i}(D)=\frac{\Mean{i}(K)}{\varphi(K)}=1.
	\]
	Hence $\Mean{i}(D,L)=\varphi(L)=\Mean{i}(D)\varphi(L)$ for every
	$L\in\Cc$. Thus $D\in\Mcal$ by
	Lemma~\ref{lem:variation}\textup{(\ref{it:maxcriterion})}, and
	$\Mean{i}(C)=\Mean{i}(D)=1$ by
	Lemma~\ref{lem:variation}\textup{(\ref{it:maxequality})}.
	Since $K-x=\varphi(K)D$, we obtain
	\[
	|\mu|=\Area{i}(K)=\varphi(K)^i\Area{i}(D)
	=\varphi(K)^i\Area{0}\rho^{i+1}.
	\]
	Hence $K$ is a translate of $(|\mu|/(\Area{0}\rho^{i+1}))^{1/i}D$.
	This completes the proof.
\end{proof}

In Section~\ref{sec:mainproof}, we shall show that \cond{3} implies
$\Mean{i}(C)=1$ for every maximizer $C$ in \eqref{eq:extremalproblem}.
The existence of a solution of \eqref{eq:problem} in $\Cc$ then follows
from Lemmas~\ref{lem:maximizers} and~\ref{lem:extremal}.

\begingroup
\setlength{\emergencystretch}{2em}
We conclude this section with two uniqueness results.

\begin{lemma}\label{lem:uniqueness}
	The following assertions hold.
	\begin{lemmaparts}
		\item\label{it:common} Suppose $C_1,C_2\in\Mcal$ and $C_1$ has
		nonempty interior. Then $C_2$ is a \mbox{translate of $C_1$}.
		\item\label{it:unique} Suppose $K_1,K_2\in\Kc$ and
		$S_i(K_1,\cdot)=S_i(K_2,\cdot)$.
		Then $K_1$ and $K_2$ differ by a translation.
	\end{lemmaparts}
\end{lemma}
\endgroup

\begin{proof}
	\abovedisplayskip=6pt plus 2pt minus 3pt
	\belowdisplayskip=6pt plus 2pt minus 3pt
	\belowdisplayshortskip=5pt plus 2pt minus 2pt
	\textup{(\ref{it:common})} Suppose $K,L\in\Mcal$. Since $o\in K\cap L$
	and $\varphi(K)=\varphi(L)=1$, we have $(K+L)/2\in\mathcal L_\mu$.
	By the Brunn--Minkowski inequality and the definition of $\rho$,
	\[
	\rho\ge\Radius{i+1}\left(\frac{K+L}{2}\right)
	\ge\frac{\Radius{i+1}(K)+\Radius{i+1}(L)}{2}=\rho.
	\]
	Thus $(K+L)/2\in\Mcal$. First suppose that both $K$ and $L$ have
	nonempty interior. Since $i+1\ge2$, equality in the Brunn--Minkowski
	inequality implies that $K=aL+x$ for some $a>0$ and $x\in\R^n$.
	Since $1=\varphi(K)=a\varphi(L)=a$, $K$ and $L$ differ by a translation.

	For $C_1,C_2$ as in \textup{(\ref{it:common})}, let $C=(C_1+C_2)/2$.
	Then $C\in\Mcal$. Since $o\in C_2$, we have $\frac12 C_1\subseteq C$,
	and hence $C\in\Kc$. By the preceding argument, $C=C_1+x$ for some
	$x\in\R^n$. Thus
	\[
	h_{C_2}(u)=2h_C(u)-h_{C_1}(u)=h_{C_1}(u)+2\ip{x}{u}
	\]
	for every $u\in\Sph$. Hence $C_2=C_1+2x$.

	\textup{(\ref{it:unique})} Let $\nu=S_i(K_1,\cdot)=S_i(K_2,\cdot)$. By
	Corollary~\ref{cor:projection}\textup{(\ref{it:hemisphere})}, $\nu$
	satisfies \cond{1} and the hemisphere condition. Applying
	Lemma~\ref{lem:extremal} with $\mu=\nu$, we obtain, after suitable
	translations,
	\[
	K_1=tC_1,\qquad K_2=tC_2
	\]
	for the same $t>0$ and two maximizers $C_1,C_2$ of the corresponding
	extremum problem. Since $C_1,C_2\in\Kc$, the assertion follows from
	\textup{(\ref{it:common})}.
\end{proof}

\section{Simple polytopes and admissible decompositions}\label{sec:polytopes}

\subsection{Spherical normal cones}\label{sec:face}

Unless otherwise stated, all polytopes are $n$-dimensional and all faces
are nonempty and proper. For a polytope $P$ and $0\le j\le n-1$, denote
by $\mathcal F_j(P)$ the set of all $j$-dimensional faces of $P$.
The $(n-1)$-dimensional and zero-dimensional faces of $P$ are called
\emph{facets} and \emph{vertices}, respectively.

\begingroup
	\abovedisplayskip=6pt plus 2pt minus 3pt
	\belowdisplayskip=6pt plus 2pt minus 3pt
	\belowdisplayshortskip=5pt plus 2pt minus 2pt
For $u\in\Sph$, let $F(P,u)$ denote the face of $P$ exposed by $u$.
For a face $F$ of $P$, denote by
\[
\mathcal N_F=\{u\in\Sph:F(P,u)=F\}
\]
the \emph{relatively open spherical normal cone} of $P$ at $F$.
By the standard properties of normal cones (see
Schneider~\cite[Section~2.4]{Schneider}), we have
\[
\overline{\mathcal N_F}=\{u\in\Sph:F\subseteq F(P,u)\}.
\]
If $F\in\mathcal F_j(P)$, then $\mathcal N_F$ is nonempty and relatively
open in the $(n-1-j)$-dimensional sphere
$\Sph\cap(\Span(F-F))^\perp$.
Since each $u\in\Sph$ exposes exactly one face of $P$, the sets
$\mathcal N_F$ form a finite Borel partition of $\Sph$.
In Section~\ref{sec:polytests}, we use this partition to decompose
$\bar\mu$, which may charge the relative boundaries of the spherical
normal cones.

We recall the following formula for the area measures of polytopes.\par\endgroup

\begin{lemma}\label{lem:face}
	Suppose $P$ is a polytope and $0\le i\le n-1$. Then
	\[
	S_i(P,\Omega)=\binom{n-1}{i}^{-1}
	\sum_{F\in\mathcal F_i(P)}
	\vol_i(F)\,\mathcal H^{n-1-i}(\mathcal N_F\cap\Omega)
	\]
	for every Borel set $\Omega\subseteq\Sph$. In particular,
	$S_i(P,\cdot)$ is concentrated on the union of the sets
	$\mathcal N_F$, $F\in\mathcal F_i(P)$, and assigns positive mass
	to each of them.
\end{lemma}

\begin{proof}
	By Schneider~\cite[Section~4.2]{Schneider}, the stated formula holds
	with $\overline{\mathcal N_F}$ in place of $\mathcal N_F$.
	For $F\in\mathcal F_i(P)$, we have
	$
	\overline{\mathcal N_F}\setminus\mathcal N_F
	=\bigcup_{G\supsetneq F}\mathcal N_G.
	$
	Since $\dim G>i$, each $\mathcal N_G$ is contained in a sphere of
	dimension $n-1-\dim G<n-1-i$. Hence the finite union has
	$\mathcal H^{n-1-i}$-measure zero. This proves the formula.
	The last assertion follows from the fact that $\mathcal N_F$ is
	nonempty and relatively open in an $(n-1-i)$-dimensional sphere.
\end{proof}

For the rest of this section, fix $1\le i\le n-1$. Let $P$ be a simple
polytope with facets $F_1,\ldots,F_m$ and corresponding outer unit normals
$u_1,\ldots,u_m$. Write $h_k=h_P(u_k)$ for $1\le k\le m$ and recall that
$I(F)=\{k:F\subseteq F_k\}$ for each face $F$ of $P$.

\begin{lemma}\label{lem:cones}
	Suppose $P$ is a simple polytope. Then the following assertions hold.
	\begin{lemmaparts}
		\item\label{it:resolution} For each face $F$ of $P$ and each
		$u\in\mathcal N_F$, there exist unique positive coefficients
		$\alpha_k(u)$, $k\in I(F)$, satisfying \eqref{eq:resolve}.
		With $\alpha_k(u)=0$ for $k\notin I(F)$, each function
		$u\mapsto\alpha_k(u)$ is bounded and Borel measurable on $\Sph$.

		\item\label{it:cluster} Suppose $0<\varepsilon<1$ and that for
		each vertex $z$ of $P$, there exists $v_z\in\Sph$ such that
		$|u_k-v_z|\le\varepsilon$ whenever $z\in F_k$. Then for each
		face $F$ of $P$, there exists $v_F\in\Sph$ such that
		\[
		|u-v_F|\le\varepsilon,\qquad
		1\le\sum_{k\in I(F)}\alpha_k(u)<2,\qquad \text{for every}\ u\in\overline{\mathcal N_F}.
		\]
	\end{lemmaparts}
\end{lemma}

\begin{proof}
	\textup{(\ref{it:resolution})} By Schneider~\cite[Section~2.4]{Schneider},
	the normal cone of $P$ at $F$ is generated by the vectors $u_k$,
	$k\in I(F)$, and has dimension $n-\dim F$. Choose a vertex $z$ of $F$.
	Since $P$ is simple, the $n$-dimensional normal cone at $z$ is
	generated by $n$ outer unit normals, which form a basis of $\R^n$.
	Hence the vectors $u_k$, $k\in I(F)$, are linearly independent.
	Since $\mathcal N_F$ is the intersection of $\Sph$ with the relative
	interior of the normal cone at $F$, every $u\in\mathcal N_F$ has a
	unique representation of the form \eqref{eq:resolve} with positive
	coefficients.
	
For $k\in I(F)$, $\alpha_k$ is the restriction to $\mathcal N_F$
	of the coordinate functional corresponding to $u_k$ in the basis
	at $z$. For $k\notin I(F)$, $\alpha_k$ vanishes on $\mathcal N_F$.
	Thus each $\alpha_k$ is bounded and continuous on $\mathcal N_F$.
	Since the sets $\mathcal N_F$ form a finite Borel partition of
	$\Sph$, each $\alpha_k$ is bounded and Borel measurable on $\Sph$.

	\textup{(\ref{it:cluster})} Choose a vertex $z$ of $F$ and let $v_F=v_z$.
	Since $z\in F_k$ for every $k\in I(F)$, we have
	$|u_k-v_F|\le\varepsilon$ by assumption. Thus,
	$
	\ip{u_k}{v_F}=1-\frac12|u_k-v_F|^2\ge1-\frac{\varepsilon^2}{2}.
	$
	
Let $u\in\overline{\mathcal N_F}$ and $G=F(P,u)$. Since $F\subseteq
	G$, we have $I(G)\subseteq I(F)$. By \textup{(\ref{it:resolution})},
	$\alpha_k(u)=0$ for $k\notin I(G)$. We may therefore sum over $I(F)$
	and obtain
	\[
	u=\sum_{k\in I(F)}\alpha_k(u)u_k,\qquad
	s:=\sum_{k\in I(F)}\alpha_k(u)\ge|u|=1,
	\]
	where the inequality follows from the triangle inequality.
	Taking the inner product of both sides of the first identity
	with $v_F$, we obtain
	\[
	1\ge\ip{u}{v_F}\ge s\left(1-\frac{\varepsilon^2}{2}\right)
	\ge1-\frac{\varepsilon^2}{2}.
	\]
	Since $0<\varepsilon<1$, it follows that
	\[
	|u-v_F|^2=2-2\ip{u}{v_F}\le\varepsilon^2,\qquad
	s\le\left(1-\frac{\varepsilon^2}{2}\right)^{-1}<2.\qedhere
	\]
\end{proof}

\subsection{Facet weights}\label{sec:weights}

Recall that $\weight_k=\int_{\Sph}\alpha_k(u)\dd\probS{i}(P,u)$ is the
weight of the facet $F_k$ of the simple polytope $P$. Define the
discrete measure
\[
\facetS{i}(P,\cdot)=\sum_{k=1}^m\weight_k\delta_{u_k},
\]
where $\delta_v$ denotes the Dirac measure at $v\in\Sph$.
Note that $\facetS{i}(P,\cdot)$ is a probability measure if and only
if $i=n-1$ (see Lemma~\ref{lem:weights}\textup{(\ref{it:balance})}).
For $L\in\Cc$, write
\[
\FacetMean{i}(P,L)
=\int_{\Sph}h_L(u)\dd\facetS{i}(P,u)
=\sum_{k=1}^m\weight_k h_L(u_k).
\]
To compare $\Mean{i}(P,L)$ and $\FacetMean{i}(P,L)$, we first establish
the following estimate.

Suppose $\tau$ is a finite nonnegative Borel
measure on $\Sph$, and denote its support by $\supp\tau$.
If~\mbox{$\supp\tau\subseteq\{u\in\Sph:|u-v|\le\varepsilon\}$}
for some $v\in\Sph$ and $\varepsilon>0$, then for every $L\in\Cc$,
\begin{equation}\label{eq:localmoment}
	0\le\int_{\Sph}h_L(u)\dd\tau(u)-h_L\left(\int_{\Sph}u\dd\tau(u)\right)
	\le\varepsilon|\tau|\|h_L\|_\infty.
\end{equation}

If $|\tau|=0$, equality holds throughout \eqref{eq:localmoment}.
Suppose $|\tau|>0$ and let $b_\tau=|\tau|^{-1}\int_{\Sph}u\dd\tau(u)$.
Choose $x\in L$ with $h_L(b_\tau)=\ip{x}{b_\tau}$. By the definition
and positive homogeneity of $h_L$, we have
\[
h_L\left(\int_{\Sph}u\dd\tau(u)\right)
=|\tau|h_L(b_\tau)=\int_{\Sph}\ip{x}{u}\dd\tau(u)
\le\int_{\Sph}h_L(u)\dd\tau(u).
\]
Since $\int_{\Sph}(u-b_\tau)\dd\tau(u)=0$, we have
\[
\int_{\Sph}|u-b_\tau|^2\dd\tau(u)
=\int_{\Sph}|u-v|^2\dd\tau(u)-|\tau|\,|b_\tau-v|^2
\le\varepsilon^2|\tau|.
\]

Hence, by the Lipschitz estimate for support functions in
Section~\ref{sec:basic} and the Cauchy--Schwarz inequality, we obtain
\[
\int_{\Sph}\big(h_L(u)-h_L(b_\tau)\big)\dd\tau(u)
\le\|h_L\|_\infty\int_{\Sph}|u-b_\tau|\dd\tau(u)
\le\varepsilon|\tau|\|h_L\|_\infty.
\]

\begin{lemma}\label{lem:weights}
	Suppose $P$ is a simple polytope. Then the following assertions hold.
	\begin{lemmaparts}
		\item\label{it:balance} The weights $\weight_1,\ldots,\weight_m$
		are positive and satisfy
		\begin{equation}\label{eq:weights}
			\sum_{k=1}^m\weight_k u_k=0,\qquad
			\sum_{k=1}^m\weight_k h_k=\Mean{i}(P),\qquad
			\sum_{k=1}^m\weight_k\ge1.
		\end{equation}
		Equality in the last inequality holds iff $i=n-1$.
		In this case,
		$\facetS{n-1}(P,\cdot)=\probS{n-1}(P,\cdot).$

		\item\label{it:discrete} If $L\in\Cc$, then
		$
		\Mean{i}(P,L)\le\FacetMean{i}(P,L),
		$
		with equality if $L=P$. Moreover, under the assumption of
		Lemma~\ref{lem:cones} \textup{(\ref{it:cluster})},
		$
		0\le\FacetMean{i}(P,L)-\Mean{i}(P,L)\le2\varepsilon\|h_L\|_\infty.
		$
	\end{lemmaparts}
\end{lemma}

\begin{proof}
	\textup{(\ref{it:balance})} Fix $1\le k\le m$ and choose an
	$i$-dimensional face $F$ of $P$ contained in $F_k$. By
	Lemma~\ref{lem:face}, $\probS{i}(P,\mathcal N_F)>0$. Since $k\in
	I(F)$, $\alpha_k(u)>0$ on $\mathcal N_F$ by
	Lemma~\ref{lem:cones}\textup{(\ref{it:resolution})}. Hence
	$\weight_k>0$.

	For $u\in\Sph$, let $F=F(P,u)$ and choose $x\in F$.
	For $k\in I(F)$, we have $x\in F_k$ and hence $\ip{x}{u_k}=h_k$.
	By \eqref{eq:resolve}, we obtain
	\[
	h_P(u)=\ip{x}{u}=\sum_{k\in I(F)}\alpha_k(u)h_k
	=\sum_{k=1}^m\alpha_k(u)h_k.
	\]
	Integrating \eqref{eq:resolve} and the above identity with respect
	to $\probS{i}(P,\cdot)$ and using \eqref{eq:masscenter} together with the
	definitions of $\weight_k$ and $\Mean{i}(P)$, we obtain the first
	two equalities in \eqref{eq:weights}.

	Taking the inner product of both sides of \eqref{eq:resolve} with
	$u$, we obtain
	\[
	1=\sum_{k=1}^m\alpha_k(u)\ip{u}{u_k}\le\sum_{k=1}^m\alpha_k(u).
	\]
	Equality holds if and only if $u_k=u$ for every $k\in I(F)$,
	or equivalently, $u\in\{u_1,\ldots,u_m\}$. Integrating with respect
	to $\probS{i}(P,\cdot)$, we obtain $\sum_{k=1}^m\weight_k\ge1$,
	with equality if and only if $\probS{i}(P,\cdot)$ is concentrated
	on $\{u_1,\ldots,u_m\}$.

Since the sets $\mathcal N_F$ are pairwise
	disjoint and $\mathcal N_{F_k}=\{u_k\}$, it follows from
	Lemma~\ref{lem:face} that this is equivalent to $i=n-1$.
	So, $\alpha_k(u_k)=1$ and $\alpha_k(u_j)=0$ for $j\ne k$.
	By Lemma~\ref{lem:face} and \eqref{eq:masscenter},
	\[
	\weight_k=\probS{n-1}(P,\{u_k\})
	=\frac{\vol_{n-1}(F_k)}{\Area{n-1}(P)}.
	\]
	Hence, $\facetS{n-1}(P,\cdot)=\probS{n-1}(P,\cdot)$.

	\textup{(\ref{it:discrete})} By the definitions of $\weight_k$ and
	$\FacetMean{i}(P,L)$, we have
	\[
	\FacetMean{i}(P,L)-\Mean{i}(P,L)
	=\int_{\Sph}\left(\sum_{k=1}^m\alpha_k(u)h_L(u_k)-h_L(u)\right)
	\dd\probS{i}(P,u).
	\]
	By \eqref{eq:resolve} and sublinearity of $h_L$, the integrand is
	nonnegative. For $L=P$, equality holds by~\eqref{eq:weights}.

	Suppose now that Lemma~\ref{lem:cones} \textup{(\ref{it:cluster})}
	applies. For $u\in\Sph$, let $F=F(P,u)$ and
	\[
	\tau=\sum_{k\in I(F)}\alpha_k(u)\delta_{u_k}.
	\]
	From Lemma~\ref{lem:cones} \textup{(\ref{it:cluster})} and
	\eqref{eq:resolve}, it follows that
	\[
	|\tau|=\sum_{k\in I(F)}\alpha_k(u)<2,\qquad\int_{\Sph}v\dd\tau(v)=u.
	\]
	Since $u_k\in\overline{\mathcal N_F}$ for $k\in I(F)$, we have
	$\supp\tau\subseteq\overline{\mathcal N_F}$.
	 From Lemma~\ref{lem:cones} \textup{(\ref{it:cluster})}, it follows that
	\mbox{$\overline{\mathcal N_F}\subseteq\{v\in\Sph:|v-v_F|\le\varepsilon\}$}.
	Applying \eqref{eq:localmoment} to $\tau$, we obtain
	\[
	0\le\sum_{k=1}^m\alpha_k(u)h_L(u_k)-h_L(u)
	\le\varepsilon|\tau|\|h_L\|_\infty\le2\varepsilon\|h_L\|_\infty.
	\]
	Integrating with respect to the probability measure
	$\probS{i}(P,\cdot)$, we obtain the desired estimate.
	For fixed $\varepsilon$ and $L$, this bound is independent of the
	number of facets of $P$.
\end{proof}

\subsection{Admissible factors}\label{sec:splitting}

Throughout this subsection, suppose that $\mu$ is a finite nonnegative
Borel measure on $\Sph$ with $|\mu|>0$.

An admissible factor for $P$ exists if and only if $\mu$ satisfies
\cond{1}. Indeed, under \cond{1}, the measures $\tau_k=\bar\mu/m$,
$1\le k\le m$, form an admissible decomposition for $P$ with factor
$\lambda=0$. Conversely, suppose
$\bar\mu=\tau_1+\cdots+\tau_m$ is an admissible decomposition for $P$
with factor $\lambda$. By admissibility and \eqref{eq:weights}, we have
$
\int_{\Sph}u\dd\bar\mu(u)
=\sum_{k=1}^m\int_{\Sph}u\dd\tau_k(u)
=\lambda\sum_{k=1}^m\weight_k u_k=0.
$
Hence, $\mu$ satisfies \cond{1}.

For any such decomposition, let $x_k\in F_k$, $1\le k\le m$.
Since $\ip{x_k}{u_k}=h_k$, it follows from admissibility and
\eqref{eq:weights} that
\[
\sum_{k=1}^m\int_{\Sph}d_P(x_k,u)\dd\tau_k(u)
=\varphi(P)-\lambda\sum_{k=1}^m\weight_k h_k
=\varphi(P)-\lambda\Mean{i}(P).
\]
By the translation invariance of $\varphi$, we have
$\varphi(P)=\int_{\Sph}d_P(x,u)\dd\bar\mu(u)$ for every $x\in P$
(see Section~\ref{sec:basic}). Thus \eqref{eq:C3scalar} and
\eqref{eq:C3integral} are equivalent.

\begin{lemma}\label{lem:universal}
	Suppose $P$ is a simple polytope. If $\lambda$ is an admissible
	factor for $P$, then
	\begin{equation}\label{eq:universal}
		\lambda\Mean{i}(P,L)\le\lambda\FacetMean{i}(P,L)\le\varphi(L)
	\end{equation}
	for every $L\in\Cc$. In particular,
	$
	0\le\lambda\le\big(\sum_{k=1}^m\weight_k\big)^{-1}\le1.
	$
	Moreover, $\lambda=1$ is an admissible factor for $P$ if and only
	if $i=n-1$ and $\bar\mu=\probS{n-1}(P,\cdot)$.
\end{lemma}

\begin{proof}
	The first inequality in \eqref{eq:universal} follows from
	Lemma~\ref{lem:weights}\textup{(\ref{it:discrete})} since $\lambda\ge0$.
	To prove the second inequality, choose an admissible decomposition
	$\bar\mu=\tau_1+\cdots+\tau_m$ for $P$ with factor $\lambda$.
	By the definition and positive homogeneity of $h_L$, we have
	\[
	\lambda\weight_k h_L(u_k)
	=h_L\left(\int_{\Sph}u\dd\tau_k(u)\right)
	\le\int_{\Sph}h_L(u)\dd\tau_k(u).
	\]
	Summing over $k$, we obtain
	\[
	\lambda\FacetMean{i}(P,L)
	\le\int_{\Sph}h_L(u)\dd\bar\mu(u)=\varphi(L).
	\]
	Taking $L=B$ in \eqref{eq:universal} and noting that $h_B=1$ on
	$\Sph$, we obtain $\lambda\sum_{k=1}^m\weight_k\le1$.
	The desired bounds for $\lambda$ now follow from \eqref{eq:weights}.

	Suppose $\lambda=1$ is an admissible factor for $P$. Then
	$\sum_{k=1}^m\weight_k=1$, and hence $i=n-1$ by
	Lemma~\ref{lem:weights}\textup{(\ref{it:balance})}.
	By \eqref{eq:universal}, we have
	\[
	\int_{\Sph}h_L(u)\dd\probS{n-1}(P,u)
	\le\int_{\Sph}h_L(u)\dd\bar\mu(u)
	\]
	for every $L\in\Cc$. Both measures are probability measures. Thus
	$\bar\mu=\probS{n-1}(P,\cdot)$ by Lemma~\ref{lem:testing}.

	Conversely, if $i=n-1$ and $\bar\mu=\probS{n-1}(P,\cdot)$, then
	$\bar\mu=\sum_{k=1}^m\weight_k\delta_{u_k}$ by
	Lemma~\ref{lem:weights}\textup{(\ref{it:balance})}. Taking
	$\tau_k=\weight_k\delta_{u_k}$, we see that $\lambda=1$ is an
	admissible factor for $P$.
\end{proof}

We next show that the second inequality in \eqref{eq:universal} is
also sufficient for admissibility. To this end, we consider the first
moments of the measures in a decomposition of $\bar\mu$.
Write \mbox{$\mathbf b_P=(\weight_1 u_1,\ldots,\weight_m u_m)$} and define
\[
Z_m=Z_m(\bar\mu)
=\big\{
\big(\int_{\Sph}u\dd\tau_k(u)\big)_{k=1}^m:
\ \tau_k\ge0,\quad\sum_{k=1}^m\tau_k=\bar\mu
\big\},
\]
where $\tau_1,\ldots,\tau_m$ are finite Borel measures on $\Sph$.
Thus $Z_m\subseteq(\R^n)^m$. By definition, a number $\lambda\ge0$
is an admissible factor for $P$ if and only if $\lambda\mathbf b_P\in Z_m$.

\begin{lemma}\label{lem:factorcriteria}
	Suppose $P$ is a simple polytope and $\lambda\ge0$. Then $\lambda$
	is an admissible factor for $P$ if and only if for every $L\in\Cc$,
	$
	\lambda\FacetMean{i}(P,L)\le\varphi(L).
	$
\end{lemma}

\begin{proof}
	The necessity follows from \eqref{eq:universal}.
	Conversely, suppose that the above inequality holds for every
	$L\in\Cc$. We show that \mbox{$\lambda\mathbf b_P\in Z_m$}.

	The set of decompositions of $\bar\mu$ into $m$ nonnegative measures
	is nonempty and convex. By the linearity of integration, so is $Z_m$.
	To prove the compactness of $Z_m$, consider a sequence of decompositions
	$\bar\mu=\sum_{k=1}^m\tau_{k,j}$, $j=1,2,\ldots$.
	Since $0\le\tau_{k,j}\le\bar\mu$ and $\Sph$ is compact, each sequence
	$(\tau_{k,j})_{j=1}^\infty$ has a weakly convergent subsequence.
	As $m$ is finite, passing to a common subsequence, we may assume
	that $\tau_{k,j}$ converges weakly to a nonnegative Borel measure
	$\tau_k$ for each $1\le k\le m$.
	By weak convergence, $\sum_{k=1}^m\tau_k=\bar\mu$.
	Since the coordinate functions are continuous, we have
	\[
	\lim_{j\to\infty}\int_{\Sph}u\dd\tau_{k,j}(u)
	=\int_{\Sph}u\dd\tau_k(u)
	\]
	for each $1\le k\le m$. Thus $Z_m$ is compact.

	We use the standard inner product
	$\ip{x}{y}=\sum_{k=1}^m\ip{x_k}{y_k}$ on $(\R^n)^m$.
	For $x=(x_1,\ldots,x_m)$ in $(\R^n)^m$, write
	$L_x=\operatorname{conv}\{x_1,\ldots,x_m\}$. We claim that
	\begin{equation}\label{eq:vectorsupport}
		h_{Z_m}(x)
		=\int_{\Sph}\max_{1\le k\le m}\ip{x_k}{u}\dd\bar\mu(u)
		=\varphi(L_x).
	\end{equation}
	Indeed, for any $z=(z_1,\ldots,z_m)\in Z_m$, choose a decomposition
	$\bar\mu=\sum_{k=1}^m\tau_k$ such that
	\mbox{$z_k=\int_{\Sph}u\dd\tau_k(u)$}. Since $x_k\in L_x$, we have
	\[
	\ip{x}{z}
	=\sum_{k=1}^m\int_{\Sph}\ip{x_k}{u}\dd\tau_k(u)
	\le\int_{\Sph}h_{L_x}(u)\dd\bar\mu(u)
	=\varphi(L_x).
	\]
	Hence $h_{Z_m}(x)\le\varphi(L_x)$.
	For $1\le k\le m$, let
	\[
	\Omega_k=\{u\in\Sph:\ip{x_k}{u}=h_{L_x}(u),\quad
	\ip{x_j}{u}<h_{L_x}(u)\text{ for }j<k\}.
	\]
	Each $\Omega_k$ is Borel by continuity. Every $u\in\Sph$ belongs
	to exactly one $\Omega_k$, namely the one with the least index
	at which the maximum is attained.
	For $1\le k\le m$, define $\tau_k(\Omega)=\bar\mu(\Omega\cap\Omega_k)$
	for every Borel set $\Omega\subseteq\Sph$. Then
	$\sum_{k=1}^m\tau_k=\bar\mu$, and for the corresponding $z\in Z_m$,
	we obtain
	\[
	\ip{x}{z}
	=\sum_{k=1}^m\int_{\Omega_k}\ip{x_k}{u}\dd\bar\mu(u)
	=\int_{\Sph}h_{L_x}(u)\dd\bar\mu(u)=\varphi(L_x).
	\]
	This proves \eqref{eq:vectorsupport}.

	For $1\le k\le m$, $\ip{x_k}{u_k}\le h_{L_x}(u_k)$ and
	$\lambda\weight_k\ge0$. Thus, by assumption and
	\eqref{eq:vectorsupport}, we obtain
	\[
	\lambda\ip{x}{\mathbf b_P}
	=\lambda\sum_{k=1}^m\weight_k\ip{x_k}{u_k}
	\le\lambda\FacetMean{i}(P,L_x)
	\le\varphi(L_x)=h_{Z_m}(x).
	\]
	Since $x\in(\R^n)^m$ is arbitrary and $Z_m$ is compact and convex,
	we obtain $\lambda\mathbf b_P\in Z_m$ by the separation theorem.
	Hence $\lambda$ is an admissible factor for $P$.
\end{proof}

In Lemma~\ref{lem:factorcriteria}, $\FacetMean{i}$ cannot in general be
replaced by $\Mean{i}$. Indeed, if $1\le i\le n-2$ and
$\bar\mu=\probS{i}(P,\cdot)$, then $\Mean{i}(P,L)=\varphi(L)$ for
every $L\in\Cc$. However, $\lambda=1$ is not an admissible factor for
$P$ by Lemma~\ref{lem:universal}.
Suppose $\mu$ satisfies \cond{1}. Since $Z_m$ is compact and convex,
the set of admissible factors for $P$ is closed and convex. It contains
$0$ by \cond{1} and is contained in $[0,1]$ by Lemma~\ref{lem:universal}.
Hence it is a closed interval $[0,\lambda_P]$, where
\mbox{$\lambda_P=\max\{\lambda\ge0:\lambda\mathbf b_P\in Z_m\}$}.

\section{Proofs of the main results}\label{sec:proof}

\subsection{Existence and uniqueness}\label{sec:mainproof}

\begin{mainrestatement}
	Suppose $1\le i\le n-1$ and $\mu$ is a finite nonnegative Borel measure
	on $\Sph$ which is not concentrated on any closed hemisphere. Then $\mu$
	is the $i$th area measure of a convex body, unique up to translation,
	if and only if the following conditions hold.
	\begin{cmconditions}
		\item[\cond{1}] $\displaystyle\int_{\Sph}u\dd\mu(u)=0$.
		\item[\cond{2}] $\displaystyle\int_{\Sph}|\ip{u}{e}|\dd\bar\mu(u)<c_{n-i}$
		for every $e\in\Sph$.
		\item[\cond{3}] For every simple polytope $P$ and every admissible
		factor $\lambda$ for $P$,
		\[
			\varphi(P)-\lambda\Mean{i}(P)\ge\frac{(1-\lambda)^2}{2i}\,\varphi(P).
		\]
	\end{cmconditions}
\end{mainrestatement}

\newcounter{cmstep}[subsection]
\newcommand{\cmproofstep}{\par\medskip\noindent
	\refstepcounter{cmstep}\textbf{Step~\thecmstep.}\enspace}

\begin{proof}[Proof of Theorem~\ref{thm:main}]
	\setlength{\emergencystretch}{1.25em}
	Uniqueness up to translation follows from
	Lemma~\ref{lem:uniqueness}\textup{(\ref{it:unique})}. By
	Corollary~\ref{cor:projection}\textup{(\ref{it:hemisphere})},
	conditions \cond{1} and \cond{2} are necessary. We prove the necessity
	of \cond{3} in Step~\ref{step:necessity} and the sufficiency of the
	three conditions in Steps~\ref{step:outer}--\ref{step:solution}.

	\cmproofstep\label{step:necessity} The necessity of \cond{3}.
	Suppose $K\in\Cc$ satisfies \eqref{eq:problem}.
	By \eqref{eq:masscenter}, $\mu$ satisfies \cond{1} and
	$\Area{i}(K)=|\mu|>0$. Thus $\dim K\ge i\ge1$ by \eqref{eq:dim}.
	Since $\probS{i}(K,\cdot)=\bar\mu$, we have
	$\Mean{i}(K,L)=\varphi(L)$ for every $L\in\Cc$.
	In particular, $a:=\Mean{i}(K)=\varphi(K)>0$ by
	Lemma~\ref{lem:maximizers}. Hence, ~\mbox{$\Radius{i+1}(K)>0$}~by~\eqref{eq:Hi}.

	Let $P$ be a simple polytope and $\lambda$ an admissible factor
	for $P$. Write $r=i+1$ and $s=1-\lambda$. By
	Lemma~\ref{lem:universal}, $0\le s\le1$. Since $P$ has nonempty
	interior, $\Radius{r}(P)$, $\Mean{i}(P)$ and $\varphi(P)$ are positive.
	Let $L=\lambda K+(sa/i)B$. We estimate $\Radius{r}(L)/\Radius{r}(K)$
	in two ways.

Taking $K$ in place of $L$ in \eqref{eq:universal}
	and using $\Mean{i}(P,B)=1$, we obtain
	\[
	\Mean{i}(P,L)
	=\lambda\Mean{i}(P,K)+\frac{sa}{i}
	\le\varphi(K)+\frac{sa}{i}=a\left(1+\frac{s}{i}\right).
	\]
	Applying \eqref{eq:lowerder} to $(K,P)$ and $(P,L)$ and
	multiplying the resulting inequalities, we obtain
	\[
	\frac{\Radius{r}(L)}{\Radius{r}(K)}
	\le\frac{\Mean{i}(K,P)}{\Mean{i}(K)}
	\frac{\Mean{i}(P,L)}{\Mean{i}(P)}
	\le\frac{\varphi(P)}{\Mean{i}(P)}\left(1+\frac{s}{i}\right).
	\]

	Meanwhile, $\Area{r}(K)=a\Area{i}(K)$ by \eqref{eq:Hi}.
	By the multi-linearity and  nonnegativity of mixed volumes, we have
	\[
	\Area{r}(L)
	\ge\lambda^r\Area{r}(K)+r\lambda^i\frac{sa}{i}\Area{i}(K)
	=\lambda^i\left(1+\frac{s}{i}\right)\Area{r}(K),
	\]
	where we have used $\lambda+rs/i=1+s/i$. We raise the upper bound for
	$\Radius{r}(L)/\Radius{r}(K)$ to the $r$th power and use
	$\Radius{r}^r=\Area{r}/\Area{0}$.
	Comparing the two estimates for $\Area{r}(L)/\Area{r}(K)$ and
	cancelling the common factor $1+s/i$, we obtain
	\[
	\lambda^i\left(\frac{\Mean{i}(P)}{\varphi(P)}\right)^r
	\le\left(1+\frac{s}{i}\right)^i.
	\]
	
Write $y=\lambda\Mean{i}(P)/\varphi(P)$. Multiplying both sides by
	$\lambda=1-s$ and using $r=i+1$, we obtain
	\[
	y^r\le(1-s)\left(1+\frac{s}{i}\right)^i
	=1-\frac{r}{i}\int_0^s t\left(1+\frac{t}{i}\right)^{i-1}\dd t
	\le1-\frac{r}{2i}s^2.
	\]
	Here the equality follows by integrating the derivative of
	$(1-t)(1+t/i)^i$ over $[0,s]$, and the last inequality from
	\mbox{$(1+t/i)^{i-1}\ge1$} for $0\le t\le s$.
	By the convexity of $t\mapsto t^r$ on $[0,\infty)$,
	$y^r\ge1+r(y-1)$. Hence $1-y\ge s^2/(2i)$, which is
	equivalent to~\eqref{eq:C3scalar}.

	We now prove sufficiency. In Steps~\ref{step:outer}--\ref{step:factors},
	we assume only \cond{1} and the hemisphere condition.
	By Lemma~\ref{lem:maximizers}, $\Mcal$ is nonempty.
	Fix $C\in\Mcal$. By Lemma~\ref{lem:extremal}, to prove the existence
	of a solution of \eqref{eq:problem} in $\Cc$, it suffices to show
	that $\Mean{i}(C)=1$.

	\cmproofstep\label{step:outer}Approximation by simple polytopes.
	Choose a decreasing sequence $(t_j)$ in $(0,1/2)$ with
	$t_j\to0^+$ as $j\to\infty$. We first construct simple polytopes
	$P_j$ such that
	\[
	C+t_jB\subseteq P_j\subseteq C+(t_j+t_j^2)B.
	\]

	Fix $j$ and let $D=C+t_jB$, $\delta=t_j^2$. For each
	$y\in\partial(D+\delta B)$, by the strict separation theorem,
	there exist $a_y\in\R^n$ and $b_y\in\R$ such that
	$h_D(a_y)<b_y<\ip{a_y}{y}$.
	By compactness, finitely many of the open half-spaces so obtained,
	say $\{x\in\R^n:\ip{a_k}{x}>b_k\}$, $1\le k\le M$,
	cover $\partial(D+\delta B)$.

	Choose $b'_k\in(h_D(a_k),b_k)$, $1\le k\le M$, so that no $n+1$
	of the hyperplanes $\{x\in\R^n:\ip{a_k}{x}=b'_k\}$ have a common
	point. Indeed, for each set of $n+1$ indices, choose a nontrivial
	linear relation among the corresponding vectors $a_k$. If the
	hyperplanes had a common point, the corresponding $b'_k$ would
	satisfy the same relation. Thus it suffices to avoid finitely many
	proper hyperplanes in the open box
	$\prod_{k=1}^M(h_D(a_k),b_k)$.

	Let
	\[
	P_j=\bigcap_{k=1}^M\{x\in\R^n:\ip{a_k}{x}\le b'_k\}.
	\]
	Since $h_D(a_k)<b'_k$ for each $k$, we have $D\subseteq P_j$.
	For every $y\in\partial(D+\delta B)$, there exists $k$ such that
	$\ip{a_k}{y}>b_k>b'_k$. Thus $P_j\cap\partial(D+\delta B)=\varnothing$.
	Any segment joining a point of $D$ to a point outside $D+\delta B$
	meets this boundary. Hence, by the convexity of $P_j$,
	\mbox{$D\subseteq P_j\subseteq D+\delta B$}.
	Thus $P_j$ is an $n$-dimensional polytope. At each vertex of $P_j$,
	the outer unit normals of the incident facets span $\R^n$, so at
	least $n$ facets meet there. By the choice of the $b'_k$, at most
	$n$ facets meet there. Hence $P_j$ is simple. The inclusions imply that
	$P_j\to C$ in the Hausdorff metric as $j\to\infty$.

	Let $z$ be a vertex of $P_j$ and choose a point $x\in C$ nearest
	to $z$, that is, \mbox{$|z-x|=\min_{y\in C}|z-y|$}.
	If $u$ is the outer unit normal of a facet containing $z$, then
	$h_{P_j}(u)=\ip{z}{u}$. By the above inclusions and the choice of $x$, we have
	$
	t_j\le h_{P_j}(u)-h_C(u)\le\ip{z-x}{u}
	\le|z-x|\le t_j+t_j^2.
	$
	Thus, $z\ne x$.

Taking $v_z=(z-x)/|z-x|$, we obtain
	\begin{equation}\label{eq:normalcontrol}
		|u-v_z|^2=2-2\frac{\ip{z-x}{u}}{|z-x|}
		\le2-\frac{2}{1+t_j}\le2t_j.
	\end{equation}
	Since $v_z$ is independent of the choice of the facet containing $z$,
	$P_j$ satisfies the assumption of
	Lemma~\ref{lem:cones}\textup{(\ref{it:cluster})} with
	$\varepsilon_j=\sqrt{2t_j}<1$.

	\cmproofstep\label{step:uniform}Uniform convergence.
	We show that $\FacetMean{i}(P_j,\cdot)$ converges uniformly to
	$\Mean{i}(C,\cdot)$ on $\mathcal L_\mu$ as $j\to\infty$.
	Let $\kappa_\mu>0$ be as in the proof of Lemma~\ref{lem:maximizers}.
	For every $L\in\mathcal L_\mu$, we have $\|h_L\|_\infty\le1/\kappa_\mu$
	by \eqref{eq:radius}. Thus, by
	Lemma~\ref{lem:weights} \textup{(\ref{it:discrete})} and
	\eqref{eq:normalcontrol},
	\[
	0\le\FacetMean{i}(P_j,L)-\Mean{i}(P_j,L)
	\le2\varepsilon_j\|h_L\|_\infty\le\frac{2\varepsilon_j}{\kappa_\mu}.
	\]

	Since $\Radius{i+1}(C)=\rho\ge1$ and $C\subseteq P_j$, we have
	\mbox{$\Area{i}(P_j)\ge\Area{i}(C)>0$} by \eqref{eq:dim} and the
	monotonicity of $\Area{i}$. By the continuity of mixed volumes,
	the function $(K,L)\mapsto\Mean{i}(K,L)$ is therefore continuous
	on the compact set $\{C,P_1,P_2,\cdots\}\times\mathcal L_\mu$
	and hence uniformly continuous there.
	Since $P_j\to C$ as~$j\to\infty$, we~obtain
	$
	\sup_{L\in\mathcal L_\mu}
	|\Mean{i}(P_j,L)-\Mean{i}(C,L)|\longrightarrow0.
	$
	The assertion follows from the triangle inequality
	and $\varepsilon_j\to0$.

	\cmproofstep\label{step:factors}The limit of $\lambda_{P_j}$.
	Let
	\[
	M_j=\max_{L\in\mathcal L_\mu}\FacetMean{i}(P_j,L).
	\]
	The maximum is attained by the compactness of $\mathcal L_\mu$ and
	the continuity of $\FacetMean{i}(P_j,\cdot)$. Since
	$B\in\mathcal L_\mu$, we have $M_j\ge\FacetMean{i}(P_j,B)\ge1$
	by \eqref{eq:weights}.

	If $\lambda$ is an admissible factor for $P_j$, then by
	Lemma~\ref{lem:factorcriteria}, $\lambda\FacetMean{i}(P_j,L)\le1$ for
	every $L\in\mathcal L_\mu$. Hence $\lambda M_j\le1$.
	Conversely, suppose $\lambda\ge0$ and $\lambda M_j\le1$.
	By \cond{1} and \eqref{eq:weights}, both $\varphi$ and
	$\FacetMean{i}(P_j,\cdot)$ are translation invariant and vanish
	on singletons. For any nonsingleton $L\in\Cc$, we have
	$\varphi(L)>0$ by Lemma~\ref{lem:maximizers}. Hence
	$(L-x)/\varphi(L)\in\mathcal L_\mu$ for every $x\in L$.
	By the homogeneity and translation invariance of
	$\FacetMean{i}(P_j,\cdot)$, we have
	\[
	\lambda\FacetMean{i}(P_j,L)
	=\lambda\varphi(L)\FacetMean{i}\left(P_j,\frac{L-x}{\varphi(L)}\right)
	\le\lambda M_j\varphi(L)\le\varphi(L).
	\]
	Thus $\lambda$ is an admissible factor for $P_j$ by
	Lemma~\ref{lem:factorcriteria}. Consequently, $\lambda_{P_j}=1/M_j$.

	Since $\varphi(L)=1$ for every $L\in\mathcal L_\mu$ and
	$C\in\mathcal L_\mu$, it follows from \eqref{eq:maxcriterion} that
	\mbox{$\max\limits_{L\in\mathcal L_\mu}\Mean{i}(C,L)=\Mean{i}(C)$}.
	Thus, by Step~\ref{step:uniform}, we obtain
	\[
	\big|M_j-\Mean{i}(C)\big|
	\le\sup_{L\in\mathcal L_\mu}
	\big|\FacetMean{i}(P_j,L)-\Mean{i}(C,L)\big|\longrightarrow0
	\]
	as $j\to\infty$. By continuity and \eqref{eq:Hi},
	$\varphi(P_j)\to1$ and $\Mean{i}(P_j)\to\Mean{i}(C)$.
	Since $\lambda_{P_j}=1/M_j$ and $\Mean{i}(C)\ge1$ by
	Lemma~\ref{lem:variation}\textup{(\ref{it:maxequality})},
	we obtain, as $j\to\infty$,
	\begin{equation}\label{eq:kj}
		\varphi(P_j)\to1,\qquad\lambda_{P_j}\to\frac1{\Mean{i}(C)},\qquad
		\lambda_{P_j}\Mean{i}(P_j)\to1.
	\end{equation}

	\cmproofstep\label{step:solution}The identity $\Mean{i}(C)=1$.
	Suppose now that $\mu$ satisfies \cond{3}. Taking $P=P_j$ and
	$\lambda=\lambda_{P_j}$ in \eqref{eq:C3scalar}, we obtain
	\[
	\varphi(P_j)-\lambda_{P_j}\Mean{i}(P_j)
	\ge\frac{(1-\lambda_{P_j})^2}{2i}\,\varphi(P_j).
	\]
	Letting $j\to\infty$ and using \eqref{eq:kj}, we obtain
	\[
	0\ge\frac1{2i}\left(1-\frac1{\Mean{i}(C)}\right)^2.
	\]
	Thus $\Mean{i}(C)=1$. By Lemma~\ref{lem:extremal}, some positive
	dilate $K$ of $C$ satisfies $S_i(K,\cdot)=\mu$.
	If $\mu$ also satisfies \cond{2}, then $K$ has nonempty interior by
	Corollary~\ref{cor:projection}\textup{(\ref{it:interior})}.
	This completes the proof.
\end{proof}

\begin{remark}\label{rem:sharpconstant}
	\setlength{\emergencystretch}{2em}
	Suppose $\mu$ satisfies the hemisphere condition and \cond{1}.
	Step~\ref{step:necessity} applies to every solution in $\Cc$, and
	in Step~\ref{step:solution} we used \cond{2} only to show that $K$
	has nonempty interior. Thus
	\begin{equation}\label{eq:compact}
		\cond{3}\quad\Longleftrightarrow\quad
		S_i(K,\cdot)=\mu\quad\text{for some }K\in\Cc.
	\end{equation}
	By Step~\ref{step:solution}, the forward implication in \eqref{eq:compact} holds
	if we replace $1/(2i)$ in \eqref{eq:C3scalar}  by any fixed $c>0$.
\end{remark}

\subsection{The Christoffel and Minkowski problems}\label{sec:endpoints}

We first consider the Christoffel problem. As usual, we regard finite
Borel measures on $\Sph$ as distributions and identify a locally
integrable function $g$ with the distribution $g\dd u$.
For every $K\in\Cc$, we have $S_1(K,\cdot)=\Box_n h_K$ in the sense
of distributions, that is, for every $f\in C^\infty(\Sph)$,
\begin{equation}\label{eq:weakfirst}
	\int_{\Sph}f(u)\dd S_1(K,u)
	=\int_{\Sph}h_K(u)\Box_n f(u)\dd u.
\end{equation}

Indeed, fix $f\in C^\infty(\Sph)$. By Section~\ref{sec:smooth},
for all sufficiently large $s>0$, $s+f$ is the support function of
a convex body $L$ with $C^2$ boundary and positive Gauss curvature.
Thus $\dd S_1(L,u)=(s+\Box_n f(u))\dd u$. By \eqref{eq:areamixed}
with $i=1$ and the symmetry of mixed volume, we obtain
\[
\int_{\Sph}(s+f)\dd S_1(K,u)
=nV(K,L,B[n-2])
=\int_{\Sph}h_K\dd S_1(L,u)
=\int_{\Sph}h_K(s+\Box_n f)\dd u.
\]
Subtracting the corresponding identity with $f=0$ and $L=sB$,
we obtain \eqref{eq:weakfirst}.

For $j\ge0$, let $\mathcal Y_j$ be the $j$th spherical harmonic
subspace of $L^2(\Sph,\dd u)$ and $\pi_j$ the orthogonal projection
onto $\mathcal Y_j$. Denote by $\mathcal D'(\Sph)$ the space of
distributions on $\Sph$ and by $\ip{T}{f}$ the action of
$T\in\mathcal D'(\Sph)$ on $f\in C^\infty(\Sph)$.
We extend $\pi_j$ and $\Box_n$ to distributions by duality,
\[
\ip{\pi_j T}{f}=\ip{T}{\pi_j f},\qquad
\ip{\Box_n T}{f}=\ip{T}{\Box_n f}.
\]

\begin{lemma}\label{lem:inverse}
	\setlength{\emergencystretch}{1em}
	Suppose $\mu$ is a finite nonnegative Borel measure on $\Sph$
	satisfying \cond{1}. Then the equation $\Box_n h=\mu$ has a unique
	distributional solution $h_\mu$ satisfying $\pi_1h_\mu=0$.
	\mbox{Moreover, in $\mathcal D'(\Sph)$,}
	\[
	h_\mu=\sum_{\substack{j\ge0\\j\ne1}}\chi_j^{-1}\pi_j\mu,
	\qquad \chi_j=\frac{(1-j)(j+n-1)}{n-1}.
	\]
\end{lemma}

\begin{proof}
	By~\cite[p.~1061]{GV}, the spherical harmonic expansion of every
	$f\in C^\infty(\Sph)$ converges to $f$ in $C^\infty(\Sph)$.
	Hence a distribution is determined by its spherical harmonic components.
	For $Y\in\mathcal Y_j$, we have $\Delta_{\mathbb S}Y=-j(j+n-2)Y$
	and hence $\Box_n Y=\chi_jY$. By duality,
	$\pi_j\Box_n T=\chi_j\pi_jT$ for every $T\in\mathcal D'(\Sph)$.
	Since $\chi_j=0$ only for $j=1$, any solution $h$ of $\Box_n h=\mu$
	with $\pi_1h=0$ satisfies $\pi_jh=\chi_j^{-1}\pi_j\mu$
	for every $j\ne1$. This proves uniqueness.

	To prove existence, note that $\pi_j f\to0$ uniformly as
	$j\to\infty$ for every $f\in C^\infty(\Sph)$. Thus
	\[
	q(f):=\sup_{j\ge0}|\ip{\pi_j\mu}{f}|
	\le|\mu|\sup_{j\ge0}\|\pi_j f\|_\infty<\infty.
	\]
	The family $(\pi_j\mu)_{j\ge0}$ is therefore pointwise bounded on the
	Fr\'echet space $C^\infty(\Sph)$. By the uniform boundedness
	principle, $q$ is a continuous seminorm. For $N\ge2$,
	\[
	\sum_{j=N}^{\infty}|\chi_j|^{-1}|\ip{\pi_j\mu}{f}|
	\le q(f)\sum_{j=N}^{\infty}|\chi_j|^{-1}.
	\]
	Since $|\chi_j|^{-1}=O(j^{-2})$ as $j\to\infty$, the series for
	$h_\mu$ converges uniformly on bounded subsets of $C^\infty(\Sph)$
	and defines a distribution.
	By orthogonality, $\pi_1h_\mu=0$ and
	$\pi_jh_\mu=\chi_j^{-1}\pi_j\mu$ for $j\ne1$.
	Since $\mathcal Y_1$ consists of the restrictions of linear
	functions to $\Sph$, we have $\pi_1\mu=0$ by \cond{1}.
	Thus \mbox{$\pi_j\Box_n h_\mu=\pi_j\mu$} for every $j\ge0$,
	and hence $\Box_n h_\mu=\mu$.
\end{proof}

\begin{proof}[Proof of Corollary~\ref{cor:christoffel}]
	Let $i=1$. Condition \cond{1} is necessary by \eqref{eq:masscenter}.
	Suppose $\mu$ satisfies \cond{1}. By \eqref{eq:compact}, \cond{3}
	holds if and only if $S_1(K,\cdot)=\mu$ for some $K\in\Cc$.
	We show that this is equivalent to $h_\mu=h_L$ in
	$\mathcal D'(\Sph)$ for some $L\in\Cc$.

	Suppose $S_1(K,\cdot)=\mu$. Since $\pi_1h_K\in\mathcal Y_1$, there
	exists $x\in\R^n$ such that $(\pi_1h_K)(u)=\ip{x}{u}$ for every
	$u\in\Sph$. Let $L=K-x$.
	Then $h_L=h_K-\pi_1h_K$ on $\Sph$, so $\pi_1h_L=0$.
	By \eqref{eq:weakfirst} and the translation invariance of $S_1$,
	we have $\Box_n h_L=S_1(L,\cdot)=\mu$.
	Hence $h_\mu=h_L$ by Lemma~\ref{lem:inverse}.
	Conversely, if $h_\mu=h_L$ for some $L\in\Cc$, then
	\mbox{$S_1(L,\cdot)=\Box_n h_L=\Box_n h_\mu=\mu$} by \eqref{eq:weakfirst}.

	By Section~\ref{sec:basic}, \cond{3} is equivalent to the existence of
	a continuous representative $g$ of $h_\mu$ whose positively
	one-homogeneous extension to $\R^n$ is convex. By continuity, $g$ is
	unique. Write $g=h_L$.
	Since $S_1(L,\cdot)=\mu\ne0$, it follows from
	Corollary~\ref{cor:projection}\textup{(\ref{it:interior})} that
	\cond{2} holds if and only if $L$ has nonempty interior, that is,
	$g(e)+g(-e)>0$ for every $e\in\Sph$. Thus \cond{2} and \cond{3}
	hold if and only if \condl{2} and \condl{3} hold.
	The assertion follows from Theorem~\ref{thm:main}.
\end{proof}

\begin{proof}[Proof of Corollary~\ref{cor:minkowski}]
	\setlength{\emergencystretch}{1.5em}
	Let $i=n-1$. By Theorem~\ref{thm:main}, it suffices to show that,
	under the hemisphere condition, \cond{2} holds and \cond{1} implies
	\cond{3}.

	Fix $e\in\Sph$. Since $\{e,-e\}$ lies in a closed hemisphere,
	$\bar\mu(\{e,-e\})<1$. As $|\ip{u}{e}|\le1$, with equality only
	for $u=\pm e$, we have
	$
	\varphi(I_e)=\int_{\Sph}|\ip{u}{e}|\dd\bar\mu(u)<1=c_1.
	$
	This proves \cond{2}.

	Suppose $\mu$ satisfies \cond{1}. Let $P$ be a simple polytope
	and $\lambda$ an admissible factor for $P$. By
	Lemma~\ref{lem:universal}, $0\le\lambda\le1$. By \eqref{eq:Hi},
	\mbox{$a:=\Mean{i}(P)=n\vol_n(P)/\Area{i}(P)>0$}. Also, $\varphi(P)>0$
	by Section~\ref{sec:basic}. If $\lambda=0$ or
	$\varphi(P)\ge a$, then
	\[
	\varphi(P)-\lambda a\ge(1-\lambda)\varphi(P)
	\ge\frac{(1-\lambda)^2}{2i}\varphi(P).
	\]
	We may therefore assume that $\lambda>0$ and $\varphi(P)<a$.

	For $0<z\le1$, let $t=a(1-z^n)/n$ and consider the inner parallel set
	\[
	P_{-t}=\{x\in\R^n:x+tB\subseteq P\}.
	\]
	Let $F_1,\ldots,F_m$ be the facets of $P$ and $u_1,\ldots,u_m$
	the corresponding outer unit normals. For $x\in P$ and $r\ge0$, it follows
	from the half-space representation of $P$ that $x+rB\subseteq P$
	if and only if $r\le d_P(x,u_k)$ for all $1\le k\le m$.
	For $x\in P\setminus P_{-t}$, choose $k$ such~that
	\mbox{$s:=d_P(x,u_k)=\min_{1\le j\le m}d_P(x,u_j)$}. Then $0\le s<t$
	and $x+sB\subseteq P$. Since $\ip{x+su_k}{u_k}=h_P(u_k)$,
	we have $x+su_k\in F_k$. Hence
	\[
	P\setminus P_{-t}\subseteq\bigcup_{k=1}^m\big(F_k+[-tu_k,o]\big).
	\]
	The sum of the volumes of these prisms is
	$t\sum_{k=1}^m\vol_{n-1}(F_k)=t\Area{i}(P)$.
	Thus, by the subadditivity of volume, we obtain
	\[
	\vol_n(P_{-t})\ge\vol_n(P)-t\Area{i}(P)=z^n\vol_n(P)>0.
	\]

	Thus $P_{-t}\in\Kc$ and $\Radius{n}(P_{-t})\ge z\Radius{n}(P)$.
	Since $P_{-t}+tB\subseteq P$, by the monotonicity and additivity of
	$\varphi$, we have $\varphi(P)\ge t+\varphi(P_{-t})$.
	By \eqref{eq:universal} and \eqref{eq:lowerder} with $i+1=n$,
	we obtain
	\[
	\varphi(P_{-t})\ge\lambda\Mean{i}(P,P_{-t})
	\ge\lambda a\frac{\Radius{n}(P_{-t})}{\Radius{n}(P)}
	\ge\lambda az.
	\]
	Thus $\varphi(P)\ge t+\lambda az$. Since $t/a=(1-z^n)/n$ and
	$n=i+1$, we have
	\[
	\frac{\varphi(P)}{a}-\lambda
	\ge\frac{1-z^n}{n}-\lambda(1-z)
	=\int_z^1(s^i-\lambda)\dd s.
	\]
	Take $z=1-(1-\lambda)/i$, so that $0<\lambda\le z\le1$.
	By the convexity of $s\mapsto s^i$, we have
	$s^i-\lambda\ge1-\lambda+i(s-1)=i(s-z)$ for $z\le s\le1$. Thus
	\[
	\varphi(P)-\lambda a\ge ia\int_z^1(s-z)\dd s
	=\frac{(1-\lambda)^2}{2i}a
	\ge\frac{(1-\lambda)^2}{2i}\varphi(P).
	\]
	This proves \cond{3} and completes the proof.
\end{proof}

\subsection{An example of nonexistence}\label{sec:cube}

\begin{example}\label{ex:cube}
	Take $n=4$ and $i=2$, and let $e_1,\ldots,e_4$ be the standard basis
	of $\R^4$. We show that the probability measure
	\[
	\mu=\frac18\sum_{j=1}^4\big(\delta_{e_j}+\delta_{-e_j}\big)
	\]
	satisfies the hemisphere condition, \cond{1} and \cond{2}, but not
	\cond{3}.

	Since $\mu$ is even, it satisfies \cond{1}. For every $e\in\mathbb
	S^3$, we have $\sum_{j=1}^4\ip{e_j}{e}^2=1$. It follows from the
	Cauchy--Schwarz inequality that
	\[
	0<\varphi(I_e)=\frac14\sum_{j=1}^4|\ip{e_j}{e}|
	\le\frac12<\frac2\pi=c_2.
	\]
	Hence \cond{2} holds, and the hemisphere condition follows
	from~\eqref{eq:hemisphere}.

	To see that \cond{3} fails, let $P=[-1,1]^4$. The cube $P$ is simple,
	and the outer unit normals $u_1,\ldots,u_8$ of its facets are precisely
	the points of $\supp\mu$. Since $h_P(u_k)=1$ for each $k$, we have
	$\varphi(P)=1$. By \eqref{eq:resolve},
	$\alpha_k(u)=\max\{\ip{u}{u_k},0\}$ for $u\in\mathbb S^3$.
	Since $\probS{2}(P,\cdot)$ is invariant under coordinate permutations
	and sign changes, all the facet weights are equal.

	The cube $P$ has 24 square faces of area 4, each with a spherical
	normal cone of length $\pi/2$, and 8 facets of volume 8.
	By Lemma~\ref{lem:face}, we have
	\[
	\Area{2}(P)=\frac{24\cdot4}{3}\frac{\pi}{2}=16\pi,\qquad
	\Area{3}(P)=64.
	\]
	Thus, by \eqref{eq:Hi} and \eqref{eq:weights},
	\[
	\Mean{2}(P)=\frac{\Area{3}(P)}{\Area{2}(P)}=\frac4\pi,\qquad
	\weight_k=\frac18\Mean{2}(P)=\frac1{2\pi}
	\]
	for $1\le k\le8$. Take $\lambda=1/\Mean{2}(P)=\pi/4$ and
	$\tau_k=\frac18\delta_{u_k}$ for $1\le k\le8$. Then $0<\lambda<1$
	and $\bar\mu=\mu=\tau_1+\cdots+\tau_8$.
	Since $\int_{\mathbb S^3}u\dd\tau_k(u)=\frac18u_k=\lambda\weight_k u_k$
	for each $k$, $\lambda$ is an~admissible~factor~for~$P$.

	However,
	\[
	\varphi(P)-\lambda\Mean{2}(P)
	=0<\frac{(1-\lambda)^2}{4}\varphi(P).
	\]
	Thus equality holds in \eqref{eq:universal} for $L=P$, whereas
	\eqref{eq:C3scalar} fails. By \eqref{eq:compact}, no
	$K\in\mathcal C^4$ satisfies $S_2(K,\cdot)=\mu$.
	Since \eqref{eq:universal} implies $\lambda\Mean{2}(Q)\le\varphi(Q)$
	for every simple polytope $Q$ and every admissible factor $\lambda$
	for $Q$, the positive constant in Remark~\ref{rem:sharpconstant}
	cannot be replaced by zero.
\end{example}

\section{The class of simple polytopes in \texorpdfstring{\cond{3}}{(C3)}}\label{sec:sharp}

Under the hemisphere condition and \cond{1}, we reduce \cond{3} to
a countable family of inequalities, one for each rational simple
polytope. Each inequality involves the optimal value of a
finite-dimensional linear program. For $1\le i\le n-2$, no uniform
bound on the number of facets~suffices.

\subsection{Reduction to rational simple polytopes}\label{sec:polytests}

Fix $1\le i\le n-1$. Suppose $\mu$ is a finite nonnegative Borel
measure on $\Sph$ satisfying \cond{1} and $|\mu|>0$. Let $P$ be a simple
polytope with facets $F_1,\ldots,F_m$ and corresponding outer unit
normals $u_1,\ldots,u_m$. Since $\varphi(P)>0$ by Section~\ref{sec:basic},
we may define, for $0\le\lambda\le1$,
\begin{equation}\label{eq:testfunction}
	G_P(\lambda)=1-\lambda\frac{\Mean{i}(P)}{\varphi(P)}
	-\frac{(1-\lambda)^2}{2i}.
\end{equation}
Then \eqref{eq:C3scalar} is equivalent to $G_P(\lambda)\ge0$.
By Section~\ref{sec:splitting}, the admissible factors for $P$ form
the interval $[0,\lambda_P]$. Since $G_P$ is concave and
$G_P(0)=1-1/(2i)>0$, inequality \eqref{eq:C3scalar} holds for every
admissible factor for $P$ if and only if $G_P(\lambda_P)\ge0$.

Recall from Section~\ref{sec:face} that the sets $\mathcal N_F$, as
$F$ ranges over all nonempty proper faces of $P$, form a finite
Borel partition of $\Sph$. For each $F$, write
$z_F=\int_{\mathcal N_F}u\dd\bar\mu(u)$ for the first moment of
$\bar\mu$ on $\mathcal N_F$.
We now consider decompositions $\bar\mu=\tau_1+\cdots+\tau_m$ in which
$\bar\mu$ is split in fixed proportions on each $\mathcal N_F$.
More precisely,
\[
\tau_k(\Omega)=\sum_Fp_{Fk}\bar\mu(\Omega\cap\mathcal N_F)
\]
for every Borel set $\Omega\subseteq\Sph$, where $p_{Fk}\ge0$ and
$\sum_{k=1}^m p_{Fk}=1$ for each $F$.
For such decompositions, the moment conditions reduce to a finite
system of linear equations. Denote by $\widetilde{\lambda}_P$ the
optimal value of the finite-dimensional linear program
\begin{equation}\label{eq:linearprogram}
	\begin{aligned}
		\max\ \lambda\quad\quad\text{subject to}\quad
		&\sum_{k=1}^m p_{Fk}=1,\qquad p_{Fk}\ge0,\\
		&\sum_F p_{Fk}z_F=\lambda\weight_k u_k,\qquad\lambda\ge0,
	\end{aligned}
\end{equation}
where the first equality holds for each face $F$, the second for
$1\le k\le m$, and $p_{Fk}\ge0$ for every pair $(F,k)$.
Thus $\widetilde{\lambda}_P$ is the largest admissible factor among
decompositions of the above form.

For each face $F$, choose $y_F\in F$. Since $h_P(u)=\ip{y_F}{u}$
on $\mathcal N_F$, we have $\varphi(P)=\sum_F\ip{y_F}{z_F}$.
Thus, by \eqref{eq:testfunction} and \eqref{eq:linearprogram},
$G_P(\widetilde{\lambda}_P)$ depends on $\bar\mu$ only through
the first moments $z_F$.

A polytope is \emph{rational} if its vertices have rational
coordinates. Every such polytope is the convex hull of a finite subset
of $\mathbb Q^n$. Hence the family of rational simple polytopes
is~countable.

\begin{theorem}\label{thm:tests}
	Suppose $1\le i\le n-1$ and $\mu$ is a finite nonnegative Borel
	measure on $\Sph$ satisfying the hemisphere condition and \cond{1}.
	Then \cond{3} holds if and only if \mbox{$G_P(\widetilde{\lambda}_P)\ge0$}
	for every rational simple polytope $P$.
\end{theorem}

\begin{proof}
	\setlength{\emergencystretch}{2em}
	\cmproofstep\label{step:tests-necessity}Necessity.
	Let $P$ be a simple polytope. Since
	$\sum_Fz_F=\int_{\Sph}u\dd\bar\mu(u)=0$ by~\cond{1}, the choice
	$\lambda=0$ and $p_{Fk}=1/m$ is feasible in \eqref{eq:linearprogram}.
	For any feasible solution of \eqref{eq:linearprogram}, the
	corresponding measures $\tau_1,\ldots,\tau_m$ satisfy
	\[
	\sum_{k=1}^m\tau_k=\bar\mu,\qquad
	\int_{\Sph}u\dd\tau_k(u)=\sum_Fp_{Fk}z_F=\lambda\weight_k u_k.
	\]
	
Thus, $\lambda$ is an admissible factor for $P$, and
	$0\le\lambda\le\lambda_P\le1$ by Lemma~\ref{lem:universal}.
	Since $0\le p_{Fk}\le1$ and the constraints are closed, the
	feasible set is compact. Hence the maximum in \eqref{eq:linearprogram}
	is attained, so that $\widetilde{\lambda}_P$ is an admissible factor
	for $P$ and $0\le\widetilde{\lambda}_P\le\lambda_P$. If \cond{3}
	holds, then $G_P(\widetilde{\lambda}_P)\ge0$.

	\cmproofstep\label{step:tests-comparison}An estimate for $\widetilde{\lambda}_P$.
	Let $\kappa_\mu>0$ be as in the proof of Lemma~\ref{lem:maximizers}.
	Suppose $P$ satisfies the assumption of
	Lemma~\ref{lem:cones}\textup{(\ref{it:cluster})} with
	$0<\varepsilon<\min\{1,\kappa_\mu\}$. We show that
	\[
	\big(1-\frac{\varepsilon}{\kappa_\mu}\big)\lambda_P
	\le\widetilde{\lambda}_P\le\lambda_P.
	\]

	Recall the notation $Z_m$ and $\mathbf b_P$ from
	Section~\ref{sec:splitting} and define
	\[
	Z_P=\big\{
	\big(\sum_Fp_{Fk}z_F\big)_{k=1}^m:
	p_{Fk}\ge0,\quad\sum_{k=1}^mp_{Fk}=1\text{ for each }F
	\big\}.
	\]
	As the linear image of a product of simplices, $Z_P$ is compact and
	convex. Each choice of the coefficients $p_{Fk}$ in the definition
	of $Z_P$ determines a decomposition of $\bar\mu$. Thus
	$Z_P\subseteq Z_m$. By~\eqref{eq:linearprogram},
	\mbox{$\widetilde{\lambda}_P=\max\{\lambda\ge0:\lambda\mathbf b_P\in Z_P\}$}.

	For $x=(x_1,\ldots,x_m)\in(\R^n)^m$, let
	$L_x=\operatorname{conv}\{x_1,\ldots,x_m\}$ and $L=L_x-x_1$.
	Then $o\in L$, and by \eqref{eq:vectorsupport} and the translation
	invariance of $\varphi$, we have \mbox{$h_{Z_m}(x)=\varphi(L_x)=\varphi(L)$}.
	For each $F$, the maximum of $\sum_{k=1}^mp_{Fk}\ip{x_k}{z_F}$
	over $p_{Fk}\ge0$ with $\sum_{k=1}^mp_{Fk}=1$ is
	$\max_{1\le k\le m}\ip{x_k}{z_F}$. Since the coefficients for
	different faces can be chosen independently, we obtain
	\[
	h_{Z_P}(x)=\sum_F\max_{1\le k\le m}\ip{x_k}{z_F}
	=\sum_Fh_{L_x}(z_F)=\sum_Fh_L(z_F),
	\]
	where the last equality follows from
	$h_{L_x}(z_F)=h_L(z_F)+\ip{x_1}{z_F}$ and $\sum_Fz_F=0$.

	For each $F$, let \mbox{$\tau(\Omega)=\bar\mu(\Omega\cap\mathcal N_F)$}.
	Since $\supp\tau\subseteq\overline{\mathcal N_F}$, by
	Lemma~\ref{lem:cones} \textup{(\ref{it:cluster})} and
	\eqref{eq:localmoment}, we obtain
	\[
	0\le\int_{\mathcal N_F}h_L(u)\dd\bar\mu(u)-h_L(z_F)
	\le\varepsilon\|h_L\|_\infty\bar\mu(\mathcal N_F).
	\]
	Summing over $F$ and using $\sum_F\bar\mu(\mathcal N_F)=1$, we obtain
	\[
	0\le h_{Z_m}(x)-h_{Z_P}(x)
	\le\varepsilon\|h_L\|_\infty
	\le\frac{\varepsilon}{\kappa_\mu}h_{Z_m}(x),
	\]
	where the last inequality follows from \eqref{eq:radius}.

	Since $\varepsilon<\kappa_\mu$ and the above inequalities hold
	for every $x$, we obtain
	\mbox{$(1-\varepsilon/\kappa_\mu)Z_m\subseteq Z_P\subseteq Z_m$}.
	Thus $\lambda_P\mathbf b_P\in Z_m$ implies
	\mbox{$(1-\varepsilon/\kappa_\mu)\lambda_P\mathbf b_P\in Z_P$}, and hence
	$\widetilde{\lambda}_P\ge(1-\varepsilon/\kappa_\mu)\lambda_P$.
	The upper bound follows from Step~\ref{step:tests-necessity}.

	\cmproofstep\label{step:tests-sufficiency}Sufficiency.
	Suppose $G_P(\widetilde{\lambda}_P)\ge0$ for every rational simple
	polytope $P$. By Lemma~\ref{lem:maximizers}, $\Mcal$ is nonempty.
	Fix~$C\in\Mcal$. We apply Steps~\ref{step:outer}--\ref{step:factors}
	of the proof of Theorem~\ref{thm:main}, which require only the
	hemisphere condition and \cond{1}.

	The approximating simple polytopes $P_j$ may be chosen to be rational.
	Indeed, in Step~\ref{step:outer} of that proof, for each
	$y\in\partial(D+\delta B)$, the strict inequalities
	$h_D(a_y)<b_y<\ip{a_y}{y}$ are preserved under sufficiently small
	perturbations of $a_y$. Thus, for each $y$, we may choose
	$a_y\in\mathbb Q^n$ before passing to a finite subcover. We may
	then choose all $b'_k$ to be rational, since removing finitely many
	proper hyperplanes from $\prod_{k=1}^M(h_D(a_k),b_k)$ leaves a
	nonempty open set. Each vertex of $P_j$ has rational coordinates,
	since it solves a nonsingular linear system with rational
	coefficients.

	By \eqref{eq:normalcontrol}, the estimate in Step~\ref{step:tests-comparison}
	applies to $P_j$ for all sufficiently large $j$, since
	$\varepsilon_j=\sqrt{2t_j}\to0$ as $j\to\infty$. Thus, using
	$\lambda_{P_j}\le1$, we obtain
	\[
	0\le\lambda_{P_j}-\widetilde{\lambda}_{P_j}
	\le\frac{\varepsilon_j}{\kappa_\mu}\longrightarrow0
	\]
	as $j\to\infty$. Thus, by \eqref{eq:kj},
	$\widetilde{\lambda}_{P_j}\to1/\Mean{i}(C)$ as $j\to\infty$.
	Since $\varphi(P_j)\to1$ and $\Mean{i}(P_j)\to\Mean{i}(C)$,
	by assumption and \eqref{eq:testfunction} we obtain
	\[
	0\le\lim_{j\to\infty}G_{P_j}(\widetilde{\lambda}_{P_j})
	=-\frac1{2i}\big(1-\frac1{\Mean{i}(C)}\big)^2.
	\]
	Thus, $\Mean{i}(C)=1$. By Lemma~\ref{lem:extremal}, \eqref{eq:problem}
	has a solution in $\Cc$. Hence, \cond{3} holds by \eqref{eq:compact}.
	This~completes~the~proof.
\end{proof}

\subsection{No uniform bound on the number of facets}\label{sec:bounded}

Throughout this subsection, let $\sigma$ denote the rotation-invariant
probability measure on $\Sph$. Thus $\dd\sigma(u)=\dd u/\Area{0}$ and
$\sigma=\probS{i}(B,\cdot)$. All densities are taken with respect to
$\sigma$. We first establish the following uniform estimate for
simple polytopes with a bounded number of facets.

\begin{lemma}\label{lem:uniform}
	Suppose $1\le i\le n-1$ and $m\ge n+1$ is an integer. There exist
	$\delta_m,\gamma_m>0$, depending only on $n,i$ and $m$, with the
	following property. If $\mu=f\sigma$ is a
	probability measure satisfying \cond{1} and
	$\|f-1\|_{L^1(\sigma)}<\delta_m$, then $\mu$ satisfies the
	hemisphere condition and \cond{2}, and $G_P(\lambda)\ge\gamma_m$
	for every simple polytope $P$ with at most $m$ facets and every
	$0\le\lambda\le1$.
\end{lemma}

\begin{proof}
	Taking $K=B$ in \eqref{eq:lowerder} and using \eqref{eq:areamixed}
	for $S_0$, we obtain
	\[
	\Radius{i+1}(L)\le\Mean{i}(B,L)
	=\int_{\Sph}h_L(u)\dd\sigma(u)=\Radius{1}(L)
	\]
	for every $L\in\Cc$. For $\mu=\sigma$, we have
	$\varphi(L)=\Radius{1}(L)$. Thus $\Radius{i+1}(L)\le1$ for every
	$L\in\mathcal L_\sigma$, with equality for $L=B$. Thus $B$ is a
	maximizer in \eqref{eq:extremalproblem}, unique up to translation by
	Lemma~\ref{lem:uniqueness}\textup{(\ref{it:common})}.

	Denote by $\mathcal Q_m$ the class of all $L\in\mathcal L_\sigma$
	that are convex hulls of at most $\binom mn$ points.
	Given a sequence in $\mathcal Q_m$, write each member as the
	convex hull of $\binom mn$ points, allowing repetitions. By
	Lemma~\ref{lem:maximizers}, all these points lie in a fixed ball.
	Passing to a subsequence, we may assume that the corresponding
	points converge. The convex hulls then converge to the convex hull
	of the limit points, which belongs to $\mathcal L_\sigma$ by
	closedness. Thus $\mathcal Q_m$ is compact. Since $m\ge n+1$,
	$\mathcal Q_m$ contains a suitably normalized $n$-dimensional
	simplex but no translate of $B$. Hence
	\[
	0<\rho_m:=\max_{L\in\mathcal Q_m}\Radius{i+1}(L)<1.
	\]
	
Let $P$ be a simple polytope with at most $m$ facets. Since each
	vertex is determined by the $n$ facets meeting at it, $P$ has at
	most $\binom mn$ vertices. Choose $x\in P$ and let
	$Q=(P-x)/\Radius{1}(P)$. Then $o\in Q$ and $\Radius{1}(Q)=1$,
	so $Q\in\mathcal Q_m$. Taking $K=Q$ and $L=B$ in
	\eqref{eq:lowerder}, and recalling that
	$\Radius{i+1}(B)=\Mean{i}(Q,B)=1$, we obtain
	$\Mean{i}(Q)\le\Radius{i+1}(Q)\le\rho_m$.

	By Lemma~\ref{lem:projection},
	$0<\Radius{1}(I_v)=\Mean{i}(B,I_v)<c_{n-i}$ for every $v\in\Sph$. For
	$\mu=f\sigma$ and $L\in\Cc$, it follows from the definition of
	$\varphi$ that
	\[
	|\varphi(L)-\Radius{1}(L)|
	=\big|\int_{\Sph}h_L(u)(f(u)-1)\dd\sigma(u)\big|
	\le\|h_L\|_\infty\|f-1\|_{L^1(\sigma)}.
	\]
	Since $\Radius{1}(I_v)$ is independent of $v$ and
	$\|h_{I_v}\|_\infty=1$, and since $\Radius{1}(L)=1$ and
	$\|h_L\|_\infty$ is uniformly bounded on $\mathcal Q_m$,
	we may choose $\delta_m>0$ such that
	\[
	0<\varphi(I_v)<c_{n-i},\qquad \varphi(L)>\frac{1+\rho_m}{2}
	\]
	for every $v\in\Sph$ and $L\in\mathcal Q_m$ whenever
	$\|f-1\|_{L^1(\sigma)}<\delta_m$. Thus \cond{2} holds. Since
	$\mu$ satisfies \cond{1}, the hemisphere condition follows
	from \eqref{eq:hemisphere}.

	By translation invariance and homogeneity,
	\[
	\frac{\Mean{i}(P)}{\varphi(P)}
	=\frac{\Mean{i}(Q)}{\varphi(Q)}
	\le\frac{2\rho_m}{1+\rho_m}<1.
	\]
	By \eqref{eq:testfunction}, $G_P(0)\ge1/2$ and
	$G_P(1)\ge(1-\rho_m)/(1+\rho_m)$. Since $G_P$ is concave on
	$[0,1]$, we~may~take
	\[
	\gamma_m=\min\big\{\frac12,\frac{1-\rho_m}{1+\rho_m}\big\}>0.
	\qedhere
	\]
\end{proof}

To show that no uniform bound on the number of facets suffices for
$1\le i\le n-2$, it remains, by Lemma~\ref{lem:uniform}, to construct
probability measures $f\sigma$ satisfying \cond{1}, with $f$ arbitrarily
close to $1$ in $L^1(\sigma)$, for which \eqref{eq:problem} has no
solution in $\Cc$. We prove the following stronger assertion.
For $e\in\Sph$ and $p\in C([-1,1])$, write $p_e(u)=p(\ip{u}{e})$.

\begin{theorem}\label{thm:finite}
	Suppose $1\le i\le n-2$, $e\in\Sph$ and $m\ge n+1$ is an integer.
	Given $\varepsilon>0$ and a finite family of real-valued functions
	$g_1,\ldots,g_N\in L^1(\sigma)$, there exists a real polynomial $p$,
	strictly positive on $[-1,1]$, such that $\mu=p_e\sigma$ is a
	probability measure satisfying the hemisphere condition, \cond{1}
	and \cond{2}, and the following assertions hold.
	\begin{lemmaparts}[iii]
		\item\label{it:matchmoments} $\|p_e-1\|_{L^1(\sigma)}<\varepsilon$ and
		$\int_{\Sph}g_k\dd\mu=\int_{\Sph}g_k\dd\sigma$ for $1\le k\le N$.
		\item\label{it:teststrict} Inequality \eqref{eq:C3scalar} holds strictly
		for every simple polytope $P$ with at most $m$ facets and every
		admissible factor $\lambda$ for $P$.
		\item\label{it:nosolution} No $K\in\Cc$ satisfies $S_i(K,\cdot)=\mu$.
	\end{lemmaparts}
	Moreover, $p$ may be chosen to be even or to satisfy
	$p(t)+p(-t)=2$ for every $t\in[-1,1]$.
\end{theorem}

\begin{proof}
	\setlength{\emergencystretch}{2em}
	\cmproofstep\label{step:finite-necessary}A necessary condition.
	For $0<t<1$, let $\Gamma_t=\{u\in\Sph:\ip{u}{e}>t\}$ be the
	open spherical cap centered at $e$.
	For $p\in C([-1,1])$, define
	\[
	\capmean_t p
	=\frac{\displaystyle\int_{\Gamma_t}\ip{u}{e}p_e(u)\dd\sigma(u)}
	{\displaystyle\int_{\Gamma_t}\ip{u}{e}\dd\sigma(u)}
	=\frac{n-1}{(1-t^2)^{(n-1)/2}}
	\int_t^1s(1-s^2)^{(n-3)/2}p(s)\dd s,
	\]
	where we used spherical coordinates and the identity
	$\int_{\Gamma_t}\ip{u}{e}\dd\sigma(u)
	=\omega_{n-1}(1-t^2)^{(n-1)/2}/\Area{0}$.
	Suppose $p>0$ on $[-1,1]$ and $S_i(K,\cdot)=p_e\sigma$ for some
	$K\in\Kc$. We claim that
	\[
	p(t)\ge\theta_i\capmean_t p,\qquad 0<t<1,
	\]
	where $\theta_i=(n-1-i)/(n-1)\in(0,1)$.

	Translate $K$ so that its centroid is at the origin. For every
	rotation $U$ fixing $e$, we have $S_i(UK,\cdot)=S_i(K,\cdot)$
	by the rotation covariance of $S_i$ and the invariance of
	$p_e\sigma$ under $U$. By
	Lemma~\ref{lem:uniqueness}\textup{(\ref{it:unique})}, $UK$ is a
	translate of $K$. Since their centroids coincide, $UK=K$. Thus $K$
	is a body of revolution about $\R e$ and its projection onto $e^\perp$
	is a ball of positive radius. By \eqref{eq:masscenter}, $p_e\sigma$
	satisfies \cond{1}. We apply the necessary condition of Mussnig and
	Ulivelli~\cite[Theorem~1.1]{MU} with $n$ replaced by $n-1$ and
	$j=i$. The function
	\[
	\frac{\displaystyle\int_{\Gamma_t}\ip{u}{e}p_e(u)\dd\sigma(u)}
	{(1-t^2)^{(n-1-i)/2}}
	=\frac{\omega_{n-1}}{\Area{0}}(1-t^2)^{i/2}\capmean_t p
	\]
	is nondecreasing in the angular radius $\alpha=\arccos t$ of
	$\Gamma_t$ and hence nonincreasing in $t$ on $(0,1)$. Since
	$\frac{\mathrm d}{\mathrm dt}\capmean_t p
	=\frac{(n-1)t}{1-t^2}[\capmean_t p-p(t)]$, we obtain
	\[
	0\ge\frac{\mathrm d}{\mathrm dt}\big[(1-t^2)^{i/2}\capmean_t p\big]
	=(n-1)t(1-t^2)^{i/2-1}\big[\theta_i\capmean_t p-p(t)\big],
	\]
	which proves the claim.

	\cmproofstep\label{step:finite-polynomials}Auxiliary polynomials.
	Let $t_0=1/2$ and fix $\zeta\in\{1,-1\}$. To violate the necessary
	condition in Step~\ref{step:finite-necessary}, it suffices to
	construct $p$ such that $\capmean_{t_0}p=1$ and $p(t_0)<\theta_i$.
	To this end, we first construct a sequence of polynomials $v_j$
	satisfying $v_j(t_0)=1$ and $\capmean_{t_0}v_j=0$.
	On the space of real polynomials $v$ satisfying \mbox{$v(-t)=\zeta v(t)$},
	define a linear map into~$\R^{N+n+2}$~by
	\[
	\mathcal T v=\big(
	\int_{\Sph}v_e\dd\sigma,\,
	\int_{\Sph}uv_e\dd\sigma,\,
	\big(\int_{\Sph}g_kv_e\dd\sigma\big)_{k=1}^N,\,
	\capmean_{t_0}v\big).
	\]
	
Let $\psi(t)=3t-4t^3$. Since $\psi(t_0)=1$ and
	$
	1-\psi(t)^2=(1-t^2)(1-4t^2)^2,
	$
	we have $|\psi(t)|\le1$ on $[-1,1]$, with equality only at
	$\pm t_0$ and $\pm1$. For $j=1,2,\ldots$, let $q_j=\psi^{2j}$
	if $\zeta=1$ and $q_j=\psi^{2j+1}$ if $\zeta=-1$. Since $\psi$
	is odd, $q_j(-t)=\zeta q_j(t)$. Moreover,
	$q_j(t_0)=\|q_j\|_\infty=1$, where $\|\cdot\|_\infty$ denotes the
	uniform norm on $[-1,1]$. Since the set
	$\{u\in\Sph:\ip{u}{e}\in\{\pm t_0,\pm1\}\}$ has $\sigma$-measure
	zero, we have $(q_j)_e\to0$ $\sigma$-almost everywhere as $j\to\infty$.
	Since $|(q_j)_e|\le1$, $|g_k(q_j)_e|\le|g_k|\in L^1(\sigma)$ and
	the denominator in $\capmean_{t_0}q_j$ is a fixed positive constant,
	by the dominated convergence theorem, it follows that as $ j\to\infty,$
	\[
	\|(q_j)_e\|_{L^1(\sigma)}\longrightarrow0,\qquad
	\mathcal T q_j\longrightarrow0.
	\]

	Let $r$ be the rank of $\mathcal T$. Choose polynomials
	$b_1,\ldots,b_r$ of the prescribed parity such that
	$\mathcal T b_1,\ldots,\mathcal T b_r$ form a basis of the range
	of $\mathcal T$. Write
	\[
	\mathcal T q_j=\sum_{k=1}^r a_{jk}\mathcal T b_k,\qquad
	\widetilde q_j=q_j-\sum_{k=1}^r a_{jk}b_k.
	\]
	Then $\mathcal T\widetilde q_j=0$ and
	$\widetilde q_j(-t)=\zeta\widetilde q_j(t)$. Since the coordinate
	functionals on the finite-dimensional range of $\mathcal T$ are
	continuous and $\mathcal T q_j\to0$, we have $a_{jk}\to0$ for each $k$.
	Thus, as $j\to\infty$,
	\[
	\|\widetilde q_j-q_j\|_\infty
	\le\sum_{k=1}^r|a_{jk}|\|b_k\|_\infty\longrightarrow0.
	\]
	 Hence $\|\widetilde q_j\|_\infty\to1$.  Consequently, as $j\to\infty$,
	\[
	\|(\widetilde q_j)_e\|_{L^1(\sigma)}
	\le\|(q_j)_e\|_{L^1(\sigma)}+\|\widetilde q_j-q_j\|_\infty
	\longrightarrow0.\]
	 Since $\widetilde q_j(t_0)\to1$, we may define
	$v_j=\widetilde q_j/\widetilde q_j(t_0)$ for all sufficiently
	large $j$. Then $v_j(t_0)=1$,
	$\mathcal T v_j=0$, \mbox{$v_j(-t)=\zeta v_j(t)$} and
	\[
	\|v_j\|_\infty\longrightarrow1,\qquad
	\|(v_j)_e\|_{L^1(\sigma)}\longrightarrow0
	\quad\quad\text{as}\ j\to\infty.
	\]

	\cmproofstep\label{step:finite-completion}Construction of $p$.
	Let $p_j=1-(1-\theta_i/2)v_j$. Then, as $j\to\infty$,
	\[
	\|p_j-1\|_\infty=(1-\theta_i/2)\|v_j\|_\infty
	\longrightarrow1-\theta_i/2<1,\qquad
	\|(p_j)_e-1\|_{L^1(\sigma)}\longrightarrow0.
	\]
	Thus, for all sufficiently large $j$, we have
	\[
	0<p_j<2,\qquad
	\|(p_j)_e-1\|_{L^1(\sigma)}<\min\{\varepsilon,\delta_m\}.
	\]
	Fix such a $j$ and let $p=p_j$ and $\mu=p_e\sigma$. Since $\mathcal T
	v_j=0$, $\mu$ is a probability measure satisfying \cond{1} and the
	moment equalities in \textup{(\ref{it:matchmoments})}. By
	Lemma~\ref{lem:uniform}, $\mu$ satisfies the hemisphere condition and
	\cond{2}. Together with \eqref{eq:testfunction}, the estimate in that
	lemma proves \textup{(\ref{it:teststrict})}.

	Since $\capmean_{t_0}v_j=0$, $\capmean_{t_0}1=1$ and
	$v_j(t_0)=1$, we obtain
	\[
	\capmean_{t_0}p=1,\qquad
	p(t_0)=\frac{\theta_i}{2}<\theta_i\capmean_{t_0}p.
	\]
	Suppose $S_i(K,\cdot)=\mu$ for some $K\in\Cc$. By \cond{2} and
	Corollary~\ref{cor:projection}\textup{(\ref{it:interior})}, $K$ has
	nonempty interior. Thus, by Step~\ref{step:finite-necessary},
	$p(t_0)\ge\theta_i\capmean_{t_0}p$, a contradiction.
	This proves \textup{(\ref{it:nosolution})}.

	If $\zeta=1$, then $p$ is even. If $\zeta=-1$, then $p(t)+p(-t)=2$.
	By the symmetry of $\sigma$, in the latter case every even function
	in $L^1(\sigma)$ has the same integral with respect to $\mu$ and
	$\sigma$. This~completes~the~proof.
\end{proof}

Let $\mu$ be as in Theorem~\ref{thm:finite}.
By Theorem~\ref{thm:finite}\textup{(\ref{it:nosolution})} and
\eqref{eq:compact}, $\mu$ fails to satisfy \cond{3}.
Hence, by Theorem~\ref{thm:tests}, $G_P(\widetilde{\lambda}_P)<0$
for some rational simple polytope $P$. Since
$\widetilde{\lambda}_P$ is admissible for $P$, it follows from
\mbox{Theorem~\ref{thm:finite}\textup{(\ref{it:teststrict})}}
that $P$ has more than $m$ facets.

\looseness=-1
Given any finite family of simple polytopes, we may choose $\mu$ in
Theorem~\ref{thm:finite} so that $\mu$ and $\sigma$ have the same first
moments $z_F$ on all their spherical normal cones. Indeed, it suffices to apply
\mbox{Theorem~\ref{thm:finite}\textup{(\ref{it:matchmoments})}} to the coordinate
functions of $u\mapsto u\mathbf1_{\mathcal N_F}(u)$ for all faces $F$
of these polytopes. Thus, for each such $P$, the linear program
\eqref{eq:linearprogram} and the value of $G_P(\widetilde{\lambda}_P)$
are the same for $\mu$ and $\sigma$.

\begin{remark}\label{rem:localexistence}
	Since $S_i(\Area{0}^{-1/i}B,\cdot)=\sigma$, it follows from
	Zhang's local existence theorem~\cite{Zhang} that, for $2\le i\le n-2$,
	\eqref{eq:problem} is solvable for even densities sufficiently close
	to $1$ in $C^\alpha(\Sph)$, $0<\alpha<1$.

	For $1\le i\le n-2$, take $\zeta=1$ in the proof of
	Theorem~\ref{thm:finite}. For all sufficiently large $j$, the
	densities $(p_j)_e$ are even and strictly positive, and
	\eqref{eq:problem} has no solution in $\Cc$ for $\mu=(p_j)_e\sigma$.
	Since $0<p_j<2$, for every $1\le q<\infty$ we have
	\[
	\|(p_j)_e-1\|_{L^q(\sigma)}^q\le\|(p_j)_e-1\|_{L^1(\sigma)}
	\longrightarrow0
	\quad\text{as }j\to\infty.
	\]
	However, by the construction in Step~\ref{step:finite-completion},
	$\|p_j-1\|_\infty\to1-\theta_i/2>0$ as $j\to\infty$.
\end{remark}

\begingroup
\renewcommand{\baselinestretch}{1.05}

\endgroup

\end{document}